\documentclass[12pt,a4paper]{amsproc}

\usepackage{lmodern,amsmath,amssymb,amsthm,amsfonts,amsrefs,mathrsfs,mathtools,microtype}
\usepackage{xcolor,enumitem}
\usepackage[margin=1.06in]{geometry}
\usepackage[hidelinks]{hyperref}

\theoremstyle{plain}

\newtheorem{theorem*}{Theorem}
\newtheorem{theorem}{Theorem}[section]
\newtheorem{maintheorem}{Theorem}[section]
\newtheorem{proposition}[theorem]{Proposition}
\newtheorem{lemma}[theorem]{Lemma}

\numberwithin{equation}{section}

\theoremstyle{definition}

\newtheorem{definition}[theorem]{Definition}

\newtheorem{notation}[theorem]{Notation}

\newtheorem{question}[theorem]{Question}

\theoremstyle{remark}

\newcommand{\bbN}{{\mathbb N}}

\newcommand{\bbR}{{\mathbb R}}
\newcommand{\bbC}{{\mathbb C}}
\newcommand{\bbZ}{{\mathbb Z}}

\newcommand{\bbF}{{\mathbb F}}

\newcommand{\bbE}{{\mathbb E}}

\newcommand{\Z}{{\mathbb Z}}

\newcommand{\cW}{{\mathcal W}}
\newcommand{\cF}{{\mathcal F}}

\newcommand{\cV}{{\mathcal V}}

\newcommand{\cM}{{\mathcal M}}
\newcommand{\cN}{{\mathcal N}}

\newcommand{\cB}{{\mathcal B}}
\newcommand{\cA}{{\mathcal A}}
\newcommand{\cS}{{\mathcal S}}
\newcommand{\cI}{{\mathcal I}}

\newcommand{\cT}{{\mathcal T}}
\newcommand{\cU}{{\mathcal U}}
\newcommand{\cL}{{\mathcal L}}
\newcommand{\Uf}{{\mathcal F}}
\newcommand{\B}{{\mathfrak B}}
\newcommand{\D}{\mathbin{\triangle}}
\newcommand{\one}{\mathbf 1}

\newcommand{\algprod}{\prod_{n\to\cW}^{\mathrm{alg}}}
\newcommand{\metprod}{\prod_{n\to\cW}^{\mathrm{met}}}
\newcommand{\los}{\L o\'s}

\DeclareMathOperator{\PSL}{PSL}
\DeclareMathOperator{\PGL}{PGL}
\DeclareMathOperator{\SL}{SL}

\DeclareMathOperator{\Int}{Int}
\DeclareMathOperator{\Ad}{Ad}
\DeclareMathOperator{\supp}{supp}
\DeclareMathOperator{\Homeo}{Homeo}
\DeclareMathOperator{\dist}{dist}

\DeclareMathOperator{\tr}{tr}
\DeclareMathOperator{\Cen}{C}

\DeclareMathOperator{\OCA}{{\mathsf{OCA}}}
\DeclareMathOperator{\ZFC}{{\mathsf{ZFC}}}

\DeclareMathOperator{\CH}{{\mathsf{CH}}}

\DeclareMathOperator{\MAsl}{{\mathsf {MA}_{\aleph_1}(\sigma\textrm{-linked})}}
\DeclareMathOperator{\id}{id}

\DeclareMathOperator{\Aut}{Aut}
\DeclareMathOperator{\Add}{Add}

\DeclareMathOperator{\Sym}{Sym}
\DeclareMathOperator{\Inn}{Inn}

\DeclareMathOperator{\pow}{{\mathscr{P}}}
\newcommand{\dH}{d_{\mathrm H}}
\title[A rigid universal sofic ultrapower group]{A universal sofic ultraproduct group with\\ trivial outer automorphism group}
\author{Ben De Bondt}
\address{Ben De Bondt, Universit\"at M\"unster, Institut f\"ur Mathematische Logik und Grundlagenforschung, Einsteinstr.\ 62, 48149 M\"unster, Germany}
\email{bdebondt@uni-muenster.de}
\author{Andreas Thom}
\address{Andreas Thom, Technische Universit\"at Dresden, Institut f\"ur Geometrie, 01062 Dresden, Germany}
\email{andreas.thom@tu-dresden.de}
\date{}
\begin{document}
	
	\begin{abstract}
		We prove that the existence of a universal sofic ultraproduct group with trivial outer automorphism group is independent of $\ZFC$. More precisely, we study the automorphisms of the metric ultraproduct groups 
		\[ S_{\Uf}:=\prod_{\Uf}\bigl(\Sym(\PSL_3(\bbF_p)),d_H\bigr)\] 
		for certain special ultrafilters $\cF$ on the set of primes, whose existence was proven to be consistent by Shelah.  These ultrafilters have the special property that they admit few isomorphisms between the (discrete) ultraproducts of certain sequences of finite incidence structures and between ultraproducts of finite fields. 
		In particular, we show using such assumptions on $\Uf$ that all automorphisms of the corresponding group $S_{\Uf}$ are inner.
		In the same models witnessing this behaviour, we show that the set of ultrafilters $\cU$ on $\bbN$ for which $S_{\cU}$ has trivial outer automorphism group is dense in $\bbN^*$. Under this assumption, we also show that the outer automorphism group of every metric reduced product of symmetric groups $\Sym(k_n)$ (for $k_n \to \infty$) with respect to the Hamming distance naturally embeds into the group of homeomorphisms of the Stone--\v Cech remainder of $\bbN$.
	\end{abstract}
	\maketitle
	\tableofcontents
	
	\section{Introduction}\label{sec:intro}
	
	In this paper we study the automorphism groups of metric ultraproducts of the groups $\Sym(n)$ with respect to the normalized Hamming distance $d_H$ and a non-principal ultrafilter $\cU$ on $\bbN$. Following Elek and Szab\'o, these groups are also known as universal sofic groups, as they provide ambient groups
	into which countable sofic groups embed, see~\cite{ES}. A basic rigidity
	question is whether a universal sofic group can have trivial outer automorphism group. P\u aunescu proved that automorphisms of a universal sofic group are automatically class-preserving, see~\cite{Paunescu}.
	However, under the Continuum Hypothesis $\CH$, every universal sofic group is
	saturated as a metric structure and therefore admits $2^{\aleph_1}$-many
	outer automorphisms, see \cite[Proposition~4.11]{FHS} and \cite[Corollary~2.6.7]{CL}. This led several authors (see the introduction of \cite{Paunescu}, the discussion following Corollary II.6.7 in \cite{CL}, and \cite[Question 4.4]{DBT}) to ask about the situation under the failure of $\CH$. The main result of this paper shows that having no outer automorphisms is nevertheless consistent with $\ZFC$, as opposed to the $\CH$ behaviour. Consequently the existence of a universal sofic group with trivial outer automorphism group is independent of $\ZFC$.
	
	Our proof is inspired by work of L\"ucke and Thomas, see \cite{LT}, which makes use of a set theoretic theorem by Shelah \cite{Shelah} on the (consistent) existence of certain special ultrafilters on $\bbN$ that admit only coordinate-wise induced isomorphisms between the corresponding ultraproducts of finite fields,
	to obtain algebraic ultraproducts of finite symmetric groups with trivial
	outer automorphism group. The corresponding possibility for universal sofic groups was anticipated by Capraro and Lupini \cite[Subsection II.6]{CL}.
	
	We start from a similar construction which is very concrete: we take 
	$\Gamma=\SL_3(\Z)$ and, for each prime $p$, consider the map $q_p:\Gamma\twoheadrightarrow K_p:=\PSL_3(\bbF_p)$ which is given by reduction modulo $p$, followed by the quotient by the center.
	In Section~\ref{sec:recovered-centralizers1}, for non-principal ultrafilters $\cF$ on the set of primes, assuming that $\cF$ exhibits the same rigidity for ultraproducts of finite fields as used by L\"ucke and Thomas, we prove strong ties between the automorphisms of 
	\[
	S_{\Uf}=\prod_{\Uf}\bigl(\Sym(\PSL_3(\bbF_p)),d_H\bigr)
	\]
	and the automorphisms of the corresponding Loeb-measure-algebra. We show that after composing with an inner automorphism, any automorphism of
	$S_{\Uf}$ fixes the right regular ultraproduct $\prod_{\cF}\rho_p(\PSL_3(\bbF_p))$ pointwise. We relate
	innerness of the remaining automorphism to its action on the Loeb
	measure algebra, and give a criterion involving an almost-everywhere
	equivariant point representative of the induced measure algebra automorphism and Loeb-product measurability.
	
	For the consistency statement below we use the same consistency theorem by Shelah, yet use it in a slightly stronger form, relying both on its consequences for ultraproducts of finite fields, as well as for ultraproducts of certain special incidence structures.
	Our first main result is the following theorem:
	\begin{maintheorem}\label{thm:A}
		It is consistent with $\ZFC$ that there exists a non-principal ultrafilter
		$\Uf$ on the set of primes such that the metric ultraproduct
		\[
		S_{\Uf}=\prod_{\Uf}\bigl(\Sym(\PSL_3(\bbF_p)),d_H\bigr)
		\]
		has trivial outer automorphism group.
	\end{maintheorem}
	
	Combining this with the aforementioned result under $\CH$, see \cite[Corollary 2.6.7]{CL}, we get that the existence of a universal sofic group with trivial outer automorphism group is independent of $\ZFC$.
	
	Let us also point out the connection with the generalized Elek--Szab\'o property studied by Hayes and Kunnawalkam Elayavalli \cite{HKE}. If $S_{\Uf}$ is a rigid universal sofic group as in Theorem~\ref{thm:A}, then equivalence of sofic embeddings up to automorphisms of $S_{\Uf}$ reduces to ordinary conjugacy inside $S_{\Uf}$. Thus, relative to this ambient universal sofic group, the generalized Elek--Szab\'o property collapses to the original Elek--Szab\'o uniqueness property; in particular, for finitely generated groups it forces amenability.
	The set-theoretic principle that we use was isolated and proven to hold in
	certain forcing extensions, in particular the $\operatorname{Add}(\omega,\aleph_3)$-extension of $L$, by Shelah \cite{Shelah}. It imposes automorphism rigidity on ultraproducts of countable structures with the strong independence property, provided the ultraproducts are constructed using certain special ultrafilters on $\bbN$. In particular, Shelah explains in \cite{Shelah}, following Duret \cite{Duret}, that finite fields fall under this theorem; in odd characteristic one may use the formula $\vartheta(x,y)\equiv\exists z\,(z^2=x+y)$ to witness the strong independence property. Consequently, in these models every isomorphism
	between two ultraproducts of finite fields constructed using
	such an ultrafilter is already a product isomorphism. We will call such
	ultrafilters \emph{rigid for finite fields}. The field is uniformly interpretable, with parameters, in fixed-rank projective special linear groups, so Shelah's theorem upgrades to the algebraic statement that every automorphism of $\prod_{\Uf}\PSL_3(\bbF_p)$ is internal.
	
	We prove Theorem~\ref{thm:A} in Section~\ref{sec:diagonal} and for this make use of ultrafilters which exhibit rigidity for ultraproducts of special incidence structures, as well as one additional tool: a positive-rate, positive-distance family of locally testable binary linear codes constructed in \cite{DELLM} which we introduce in Section~\ref{sect:codes}.
	
	Here is a sketch of the approach followed in Section~\ref{sec:diagonal}. We will throughout denote $K_p := \PSL_3(\bbF_p)$.
	We view $S_{\Uf}$ as a subgroup of the unitary group of the tracial metric
	ultraproduct $\prod_{\Uf}M_{|K_p|}(\bbC)$ through permutation matrices.
	Hayes and Kunnawalkam Elayavalli showed, using results of P\u aunescu
	\cite{Paunescu}, that every automorphism of a universal sofic group extends to the von Neumann algebra it generates and preserves the Loeb diagonal, see \cite{HKE}. Thus every automorphism of $S_{\Uf}$ induces a
	measure-preserving automorphism of the Loeb measure algebra which
	intertwines the natural action.  We let $\PSL_3(\bbF_p)$ act on itself by 
	$\rho_p(g)(x)=xg^{-1}$ and use Kazhdan's property (T) to get an explicit distance formula for the image of this action. This allows to encode field operations by group words, and the rigidity property of the ultrafilter for ultraproducts of finite fields lifts the induced field isomorphisms coordinatewise. These lifts allow a permutation and two subsets of $K_p$ to encode how certain finite sequences of subsets of $K_p$ are transformed under the induced measure algebra automorphism. We apply this  construction to the fixed family of locally testable binary linear codes. Local testability makes the distance to the code definable in the group and measure-algebra sorts. The image of the code therefore also has separated finite representatives. The rigidity property of the ultrafilter for incidence structures now lifts the map on the code. This yields a coordinate lift on a positive-measure Boolean ideal; a finite stability argument and a finite gluing argument then allow to turn this into a permutation acting on the entire measure algebra. Faithfulness of this action proves that the original group automorphism is inner. 
	
	A related rigidity phenomenon was recently obtained for metric reduced
	products. The authors studied in \cite{DBT} metric reduced products of
	symmetric groups, i.e.\ groups of the form
	\[
	\Sym[(k_n)_n]=\prod_n\Sym(k_n)\big/
	\{(a_n)_n:\limsup_n d_H(a_n,1)=0\},
	\]
	and proved that, assuming the set theoretic axioms $\OCA$ and $\MAsl$,
	every isomorphism $\Sym[(k_n)_n]\cong\Sym[(l_n)_n]$ is trivial in the
	following sense: after conjugating in the target, it is induced by an
	almost permutation $f$ of $\bbN$, together with canonical cut-and-lift maps between $\Sym(k_{f(n)})$ and $\Sym(l_n)$, where $k_{f(n)}/l_n\to1$.
	Consequently, under these forcing axioms,$\Sym[(k_n)_n]\cong\Sym[(l_n)_n]$ if and only if the two sequences are asymptotic almost rearrangements of one another, and the outer automorphism group of $\Sym[(k_n)_n]$ is precisely the group of almost permutations $f$ satisfying $k_{f(n)}/k_n\to 1$. In particular, if the sequence $(k_n)_n$ is sufficiently sparse, then $\Sym[(k_n)_n]$ has trivial outer automorphism group. Along the way we also proved, just assuming $\ZFC$, that every automorphism of $\Sym[(k_n)_n]$ induces a canonical homeomorphism of the Stone--\v Cech remainder $\bbN^*$.
	
	In the same models produced by Shelah containing special ultrafilters, we now show something weaker but still remarkable: first of all, the set of ultrafilters $\Uf$ on $\bbN$ for which the metric ultraproduct $\prod_{\Uf}(\Sym(n),d_H)$ has trivial outer automorphism group is dense in $\bbN^*$. 
	Secondly, we derive the following second main result:
	\begin{maintheorem}\label{thm:B}
		If there exists a nonprincipal ultrafilter $\cF$ on $\bbN$ which is rigid for 
		$t^{\mathrm{ind}}_1$-incidence structures, then for every sequence $(k_n)_n$
		with $k_n\to\infty$, there is a canonical short exact sequence
		\[
		1\longrightarrow\Sym[(k_n)_n]\longrightarrow
		\Aut(\Sym[(k_n)_n])\xrightarrow{\ \Theta\ }G_{(k_n)}
		\longrightarrow1,
		\]
		where $G_{(k_n)}\le\Homeo(\bbN^*)$.
	\end{maintheorem}
	
	The paper is organized as follows. Section~\ref{sec:shelah} states the
	incidence and finite-field consequences of Shelah's theorem and derives
	the results about automorphism groups of ultraproducts of finite groups
	of Lie type $\PSL_3$. Section~\ref{sect:codes} introduces the results on locally testable codes used in the subsequent section. Section~\ref{sec:diagonal} proves Theorem~\ref{thm:A}. Section~\ref{sec:recovered-centralizers1} directly uses the regular-action coming from $\SL_3(\Z)$ to obtain recovery and normalization
	statements under finite-field rigidity of the ultrafilter, together with a point-map criterion for innerness. Finally, Section~\ref{sec:applications} shows that the set of ultrafilters $\Uf$ for which $S_{\Uf}$ has trivial outer automorphism group is dense in $\bbN^*$, and proves Theorem~\ref{thm:B}. Appendix~\ref{sec:app} records some standard but slightly technical lemmas on metric model theory that are used in Section~\ref{sec:diagonal} and Section~\ref{sec:recovered-centralizers1}.
	
	\section{Shelah's finite-field isomorphism theorem}\label{sec:shelah}
	
	\subsection{Finite-field rigidity}
	Shelah proved that, consistently, there are non-principal ultrafilters
	for which ultraproducts of countable structures with the strong
	independence property admit no unexpected isomorphisms
	\cite[Theorem 4.3]{Shelah}. We use the following form of this result recorded in Theorem~\ref{thm:shelah}, as well as its consequence for finite fields.
	
	\begin{definition} We call the \emph{incidence language} the first order two sorted language $\cL_{inc}$ consisting of the sorts $\cS_P$ and $\cS_Q$ and a binary relation $R$ between elements of the $\cS_P$-sort and elements of the $\cS_Q$-sort. We say $x,y$ are \emph{incident} if they are $R$-related.
		By a \emph{$t^{\mathrm{ind}}_1$-incidence structure}, we mean an $\cL_{inc}$-structure $\cM = (P^\cM,Q^\cM,R^\cM)$ (hence $P^\cM,Q^\cM$ are disjoint sets and $R^\cM \subseteq P^\cM \times Q^\cM$) that satisfies the following two axioms:
		\begin{enumerate}
			\item For any $h\ge1$ and any $2h$ distinct elements $x_1, \ldots,x_{2h}$ of $P^\cM$ there is an element of $Q^\cM$ that is
			incident with the first $h$ elements $x_1, \ldots,x_{h}$ and with none of the last $h$ elements $x_h, \ldots,x_{2h}$.
			\item For any two distinct elements of $Q^\cM$ there exists an element of $P^\cM$ that is incident with one of both but not with the other.
		\end{enumerate}
	\end{definition}
	
	\begin{definition}
		A non-principal ultrafilter $\cW$ on a infinite set $I$ is \emph{rigid for $t^{\mathrm{ind}}_1$-incidence structures} if it has the property that for every two sequences $(\cM_i)_{i \in I}$ and $(\cN_i)_{i \in I}$ of finite $\cL_{inc}$-structures whose ultraproducts $\prod_{\cW}\cM_i$ and  $\prod_{\cW}\cN_i$ are $t^{\mathrm{ind}}_1$-incidence structures, every isomorphism between $\prod_{\cW}\cM_i$ and  $\prod_{\cW}\cN_i$ is induced by a sequence $(\varphi_i)_{i\in E}$ of coordinatewise isomorphisms $\varphi_i:  \cM_i \to \cN_i$ on a set $E \in \cW$.
	\end{definition}
	
	The following theorem summarizes the set theoretic input by Shelah from \cite{Shelah} that we will make us of.
	
	\begin{theorem*}[Shelah \cite{Shelah}, see section 4]$\;$ \label{thm:shelah}
		\begin{enumerate}
			\item The statement
			\[\text{there exists a non-principal ultrafilter $\cW$
				on $\bbN$ that is rigid for $t^{\mathrm{ind}}_1$-incidence structures.} \]
			is consistent with $\ZFC$. More precisely, this statement can always be forced to hold in some generic extension of $V$ an in particular it holds in the $\Add(\omega,\aleph_3)$-extension of Gödel's constructible universe~$L$.
			\item If $\cW$ is a non-principal ultrafilter on $\bbN$ that is rigid for $t^{\mathrm{ind}}_1$-incidence structures, then it is also rigid for finite fields. I.e. whenever $(E_i)$ and $(E_i')$ are sequences of finite fields and $\prod_{\cW}E_i\cong\prod_{\cW}E_i'$, then $\{i:E_i\cong E_i'\}\in\cW$ and every isomorphism between such finite-field ultraproducts is, modulo $\cW$, induced by coordinatewise field isomorphisms.
		\end{enumerate}
	\end{theorem*}
	
	The proof of
	Theorem~\ref{thm:A} will show that the ultraproduct group
	\[
	\prod_{\Uf}\bigl(\Sym(\PSL_3(\bbF_p)),d_H\bigr)
	\]
	has only inner automorphisms whenever $\Uf$ is a non principal ultrafilter on the set of primes that is rigid for $t^{\mathrm{ind}}_1$-incidence structures. In particular, the situations described in Theorems~\ref{thm:A} and~\ref{thm:B} arise in the model obtained by adding $\aleph_3$ Cohen reals to $L$.
	
	\subsection{Recognition and field recovery for \texorpdfstring{$\PSL_3$}{PSL3}}
	We will use the following results on the family of groups $\PSL_3(E)$ for
	$E$ a finite field.
	
	\begin{theorem}\label{thm:recognition}
		There is a first-order sentence $\sigma_{A_2}$ in the language of groups
		such that, for every finite group $G$, $G\models\sigma_{A_2}$ if and only
		if $G\cong\PSL_3(E)$ for some finite field~$E$.
		
		In particular, if $(G_i)_i$ is a sequence of finite groups and
		\[
		\prod_{\cU}G_i\equiv\prod_{\cU}\PSL_3(E_i)
		\]
		for some sequence of finite fields $E_i$, then, after discarding a
		$\cU$-small set of indices, there are finite fields $E_i'$ such
		that
		\[
		G_i\cong\PSL_3(E_i').
		\]
	\end{theorem}
	\begin{proof}
		Thomas showed in \cite[Theorem 18]{Thomas} that for any fixed Lie type
		the corresponding class of Chevalley groups is finitely axiomatisable. We
		only need the special case of this result for the untwisted Chevalley
		groups of type $A_2$.
	\end{proof}
	
	\begin{theorem}\label{thm:standard}
		Let $K$ and $E$ be fields. Except for finitely many small exceptional
		choices of the fields $E,K$, every isomorphism $\PSL_3(K)\cong\PSL_3(E)$ is standard in the following sense: it is induced by a field isomorphism $K\cong E$, followed by conjugation with an element in $\PGL_3(E)$, and possibly by the graph automorphism $g\mapsto(g^{-1})^t$. In particular,
		\[
		\PSL_3(K)\cong\PSL_3(E)\quad\Longrightarrow\quad K\cong E.
		\]
		Consequently, for sequences of finite fields $(E_i)$ and $(E_i')$,
		every isomorphism
		\[
		\prod_{\cU}\PSL_3(E_i)\cong \prod_{\cU}\PSL_3(E_i')
		\]
		induces an isomorphism of ultraproducts of fields
		$\prod_{\cU}E_i\cong\prod_{\cU}E_i'$, and, modulo this field
		isomorphism, the remaining conjugation and graph parts are represented
		coordinatewise.
	\end{theorem}
	\begin{proof}
		We first recall the required abstract automorphism theorem. For $n\ge3$,
		and apart from the usual small exceptional cases, every isomorphism
		$\PSL_n(F)\to\PSL_n(F')$ between projective special linear groups over
		fields is standard: it is induced by a field isomorphism $F\cong F'$,
		followed by a projective linear conjugation, and possibly by the graph
		automorphism $g\mapsto(g^{-1})^t$. For $n=3$ this is a classical
		consequence of the fundamental theorem of projective geometry; see
		Dieudonn\'e \cite[Chapters IV--V]{Dieudonne}. Equivalently, one may use
		the Borel--Tits theorem on abstract homomorphisms of isotropic simple
		algebraic groups \cite{BT}. In the finite-field case this is also
		contained in Steinberg's description of automorphisms of finite linear
		groups \cite{Steinberg}.
		
		Now let
		\[
		\alpha:\prod_{\cU}\PSL_3(E_i)\to\prod_{\cU}\PSL_3(E_i')
		\]
		be an isomorphism. If one sequence of field orders is bounded on a
		member of $\cU$, its group ultraproduct is finite. The other
		group ultraproduct, and hence the other sequence of field orders, is
		then bounded as well. On a member of $\cU$ both sequences can
		be identified with fixed finite fields. The finite-field version of
		the standard isomorphism theorem gives the field isomorphism and the
		diagonal and graph parts of $\alpha$, all represented coordinatewise.
		This proves the assertion in this case.
		
		Otherwise both field-order sequences tend to infinity along $\cU$. Put $E=\prod_{\cU}E_i$, and $E'=\prod_{\cU}E_i'$. The groups $\prod_{\cU}\PSL_3(E_i)$ and $\prod_{\cU}\PSL_3(E_i')$ are canonically identified with $\PSL_3(E)$ and $\PSL_3(E')$, respectively, using the uniform
		interpretation of these groups in their defining fields. Since the
		orders of the coordinate fields tend to infinity along $\cU$,
		$E$ and $E'$ are infinite pseudofinite fields, so the small finite
		exceptional cases in the preceding automorphism theorem do not occur.
		Hence $\alpha$ has the form $g\mapsto a\sigma(g)a^{-1}$ or
		$g\mapsto a(\sigma(g)^{-1})^ta^{-1}$, where $\sigma:E\to E'$ is a field isomorphism and $a\in\PGL_3(E')$.
		
		By Ryten's uniform bi-interpretability theorem for fixed Lie type
		\cite{Ryten}, the field $E$ is also uniformly interpretable, with
		parameters, in $\PSL_3(E)$, and similarly for $E'$. With compatible
		choices of the interpreting parameters, the standard decomposition
		above gives the field isomorphism $\sigma:E\to E'$. Written in
		ultraproduct notation, this is an isomorphism
		\[
		\prod_{\cU}E_i\cong\prod_{\cU}E_i'.
		\]
		It remains only to observe that the non-field-theoretic part is
		internal. Indeed, also $\PGL_3(E')\cong\prod_{\cU}\PGL_3(E_i')$ by \L o\'s's theorem, since $\PGL_3$ is uniformly interpretable in the field. Thus $a=[a_i]_{\cU}$ for suitable $a_i\in\PGL_3(E_i')$, and conjugation by $a$ is represented by the coordinatewise conjugations by the $a_i$.
		The graph automorphism $g\mapsto(g^{-1})^t$ is plainly coordinatewise.
		Therefore an isomorphism of the two ultraproducts induces an isomorphism of the corresponding field ultraproducts, and, modulo this field isomorphism, the remaining projective diagonal and graph parts are represented coordinatewise.
	\end{proof}
	
	We call an automorphism of an algebraic ultraproduct $\prod_{\Uf}G_i$ \emph{internal} if it is induced, modulo $\Uf$, by coordinatewise automorphisms of the factors $G_i$. We denote the group
	of such automorphisms by $\Int(\prod_{\Uf}G_i)$.
	
	\subsection{Internality for the \texorpdfstring{$\PSL_3$}{PSL3} ultraproduct}
	Combining the results from the previous sections, we obtain the following
	consequence:
	
	\begin{proposition}\label{prop:internal}
		Let $\Uf$ be an ultrafilter on the set of primes that is rigid for finite fields. Put $K_p:=\PSL_3(\bbF_p)$. Then
		\[
		\Aut\left(\prod_{\Uf}K_p\right)=
		\Int\left(\prod_{\Uf}K_p\right).
		\]
		Moreover, if $(E_p)$ is a sequence of finite fields and
		$\prod_{\Uf}\PSL_3(E_p)\cong\prod_{\Uf}\PSL_3(\bbF_p)$, then
		$\{p:E_p\cong\bbF_p\}\in\Uf$.
	\end{proposition}
	\begin{proof}
		Let $\alpha\in\Aut(\prod_{\Uf}K_p)$. By Theorem~\ref{thm:standard}, the automorphism $\alpha$ induces an automorphism of the corresponding field ultraproduct $\prod_{\Uf}\bbF_p$. Because $\cF$ is rigid for finite fields, this field automorphism is represented, modulo $\Uf$, by coordinatewise field automorphisms.
		The diagonal and graph parts in Theorem~\ref{thm:standard} are also
		coordinatewise. Hence $\alpha$ is induced, modulo $\Uf$, by
		automorphisms of the finite groups $K_p$. Thus $\alpha$ is internal.
		
		For the final assertion, the orders of the fields $E_p$ must tend to
		infinity along $\Uf$, since otherwise the group ultraproduct on that side
		would be finite. An isomorphism $\prod_{\Uf}\PSL_3(E_p)\cong\prod_{\Uf}\PSL_3(\bbF_p)$ induces, by
		Theorem~\ref{thm:standard}, an isomorphism of field ultraproducts
		$\prod_{\Uf}E_p\cong\prod_{\Uf}\bbF_p$. The rigidity property of $\cF$ gives $\{p:E_p\cong\bbF_p\}\in\Uf$.
	\end{proof}
	
	\section{The Dinur--Evra--Livne--Lubotzky--Mozes family of locally testable codes}
	\label{sect:codes}
	
	Our proof of Theorem~\ref{thm:A} makes in addition use of a family of \emph{locally testable} linear codes with particularly convenient properties that will allow us to define the algebraic ultraproduct of these codes within certain metric ultraproduct structures associated to the groups $\prod_{\Uf}\bigl(\Sym(\PSL_3(\bbF_p)),d_H\bigr)$. The existence of such codes with associated Boolean test functions meeting all our requirements was established in \cite[Theorems 4.1 and 4.3, and Section 4.3]{DELLM}.
	The following lemma lists precisely the properties we need. 
	
	\begin{lemma}\label{lem:codes}
		There are constants $\rho,\delta>0$, $L\ge1$, and an integer
		$q\ge1$ such that every sufficiently large finite set $X$, with
		$M=|X|$, admits a binary linear code $C_X\le\bbF_2^X$,
		permutations $\sigma_1,\ldots,\sigma_q\in\Sym(X)$, and functions $P_x:\bbF_2^q\to\{0,1\}$, $x\in X$, satisfying
		\begin{equation*}
			\dim_{\bbF_2} C_X\ge\rho M,
			\qquad d_\triangle(c,c')\ge\delta
			\quad(c\ne c'\text{ in }C_X).
		\end{equation*}
		Writing, for $w \in \bbF_2^X$,
		\[
		\operatorname{Bad}_X(w):=
		\{x \in X:P_x(w(\sigma_1(x)),\ldots,w(\sigma_q(x)))=0\},
		\]
		one has
		\begin{equation}\label{eq:test}
			\operatorname{Bad}_X(c)=\varnothing\quad(c\in C_X),
			\qquad
			\dist_\triangle(w,C_X)
			\le L\frac{|\operatorname{Bad}_X(w)|}{M}
			\quad(w\in\bbF_2^X).
		\end{equation}
		The distance $d_\triangle$ used here is the Hamming distance normalized by factor $M$.
	\end{lemma}
	
	To check that the codes from \cite{DELLM} indeed have these required properties, we first note the following straightforward fact.
	
	\begin{lemma}\label{lem:permutationtests}
		Suppose that $Y,V$ are disjoint subsets of a finite set $X$,
		that $y_1,\ldots,y_{q_0}:V\to Y$ have fibers of size at most
		$d_0$, and that $Q_v:\bbF_2^{q_0}\to\{0,1\}$ are functions, for $v\in V$. For $w\in\bbF_2^X$, put
		\[
		R(w)=\{v\in V:Q_v(w(y_1(v)),\ldots,w(y_{q_0}(v)))=0\}.
		\]
		There are $q=1+q_0d_0$ permutations
		$\sigma_1,\ldots,\sigma_q$ of $X$ and functions
		$P_x:\bbF_2^q\to\{0,1\}$, $x\in X$, such that for all $w \in \bbF_2^X$:
		\[
		\{x \in X:P_x(w(\sigma_1(x)),\ldots,w(\sigma_q(x)))=0\} =\{x\in X\setminus Y:w(x)=1\}\cup R(w).
		\]
	\end{lemma}
	
	\begin{proof}
		For each $j$, partition $V$ into $d_0$ sets $V_{j,k}$ on which
		$y_j$ is injective, allowing empty parts. Construct the sequence 	$\sigma_1,\ldots,\sigma_q$ of permutations by running through (in that order) the parts
		\[ V_{1,1} \ldots V_{1,d_0} \ldots V_{2,1} \ldots V_{2,d_0} \ldots  V_{j,1} \ldots V_{j,d_0} \ldots V_{q_0,1} \ldots V_{q_0,d_0}  \]
		and	extending every partial injection $y_j|_{V_{j,k}}$ to a permutation of $X$, and appending at the end the identity.
		
		We next define the Boolean functions $P_x:\bbF_2^q\to\{0,1\}$ for $x\in X$. For all  $x\in Y$, define $P_x$ to be the constant function with value 1. 	When $x\in V$, define $P_x(\epsilon_1,\ldots, \epsilon_{q-1},1)=0$ and $P_x(\epsilon_1,\ldots, \epsilon_{q-1},0) = Q_x(\epsilon_{l_1}, \ldots, \epsilon_{l_{q_0}})$ where the indices $l_j$ are such that for all $j=1 \ldots q_0$ we have $l_j = (j-1)d_0+k_j$ and $k_j$ is the unique index such that $V_{j,k_j}$ contains $x$. For all $x\notin Y \cup V$, let $P_x(\epsilon_1,\ldots, \epsilon_{q})=1-\epsilon_{q}$. It is straightforward to check that for these choices of permutations $\sigma_1,\ldots,\sigma_q$ of $X$ and Boolean functions $P_x:\bbF_2^q\to\{0,1\}$, $x\in X$ we get that indeed for all $w \in \bbF_2^X$:
		\[
		\{x \in X:P_x(w(\sigma_1(x)),\ldots,w(\sigma_q(x)))=0\} =\{x\in X\setminus Y:w(x)=1\}\cup R(w).
		\]
	\end{proof}
	
	\begin{proof}[Proof of Lemma~\ref{lem:codes}]
		We use the family of left/right Cayley expander codes constructed in \cite[Theorems 4.1 and 4.3, and Section 4.3]{DELLM}, with one fixed positive rate. Using the terminology and notation from \cite{DELLM}, let $C_1\le\bbF_2^r$ be the fixed base code in this construction, and put
		\[C_0=C_1\otimes C_1\le\bbF_2^{r\times r}.\] 
		Write $V_i=G_i$ for the vertex set and $Y_i$ for the set of squares of the left/right Cayley complex with generator sets $A_i,A_i$, where $|A_i|=r$. Put $h_i=|V_i|$ and $m_i=|Y_i|$.
		
		For each $i$, fix a bijection $\beta_i:\{1,\ldots,r\}\to A_i$.
		We identify $\bbF_2^{A_i}$ with $\bbF_2^r$ by $f\mapsto f\circ\beta_i$; the corresponding identification on the tensor products sends
		\[f\in\bbF_2^{A_i\times A_i}\quad\mapsto\quad\bigl(f(\beta_i(u),\beta_i(v))\bigr)_{u,v=1}^r.\]
		Put $q_0=r^2$, fix an ordering $(u_j,v_j)_{j=1}^{q_0}$ of $\{1,\ldots,r\}^2$, and define
		\[y_{i,j}:V_i\to Y_i,\qquad y_{i,j}(g)=[\beta_i(u_j),g,\beta_i(v_j)].\]
		Define the Boolean function $Q:\bbF_2^{q_0}\to\{0,1\}$ by
		\[Q(z)=1\quad\Leftrightarrow\quad (z_{(u,v)})_{u,v=1}^r\in C_0,\]
		where $z_{(u_j,v_j)}$ denotes $z_j$.
		Thus $Q$ is independent of $i$ and of the vertex.
		
		For $z\in\bbF_2^{Y_i}$, put $R_i(z)=\left\{g\in V_i: Q\bigl(z(y_{i,1}(g)),\ldots,z(y_{i,q_0}(g))\bigr)=0\right\}.$ The test at $g\in V_i$ accepts precisely when
		\[\bigl(z([\beta_i(u),g,\beta_i(v)])\bigr)_{u,v=1}^r\in C_0.\]
		By \cite[Definition 3.3 and Lemma 3.4]{DELLM}, the left/right Cayley expander code is given by
		\[D_i=C[G_i,A_i,A_i,C_1]=\{z\in\bbF_2^{Y_i}:R_i(z)=\varnothing\}.\]
		By \cite[Proposition 3.6 and the proof of Theorem 4.3]{DELLM}, applied to the family constructed in \cite[Section 4.3]{DELLM}, there are constants
		$\rho_0,\delta_0,\kappa_0>0$, independent of $i$, such that
		\[\dim_{\bbF_2}D_i\ge\rho_0m_i,\qquad d_{Y_i}(c,c')\ge\delta_0
		\quad(c\ne c'\text{ in }D_i),\]
		and
		\[\frac{|R_i(z)|}{h_i}\ge\kappa_0\dist_{Y_i}(z,D_i) \qquad(z\in\bbF_2^{Y_i}).\]
		Here distances on $\bbF_2^{Y_i}$ are normalized by $m_i$.
		
		By \cite[Definition 2.1]{DELLM}, every square class contains at most four triples. For fixed $j$, the triples $(\beta_i(u_j),g,\beta_i(v_j))$ are distinct as $g$ varies. Consequently, every $y_{i,j}$ has fibres of size at most four, and \[\frac{r^2}{4}h_i\le m_i\le r^2h_i.\]			
		In this construction, \[h_i=\frac{t_i^3-t_i}{2},\] where $(t_i)_i$ enumerates the primes in a fixed arithmetic progression. The prime number theorem in arithmetic progressions therefore gives $h_{i+1}/h_i\to 1$.
		
		Now let $X$ be a sufficiently large finite set and put $M=|X|$. Choose the largest $i$ such that $(r^2+1)h_i\le M$. For all sufficiently large $M$, this choice satisfies
		\[m_i+h_i\le M<(r^2+1)h_{i+1}\le2(r^2+1)h_i\le B_1m_i,\qquad B_1=\frac{8(r^2+1)}{r^2}.\]
		Choose injections
		\[e_Y:Y_i\to X,\qquad e_V:V_i\to X\]
		with disjoint ranges, and put $Y=e_Y(Y_i)$ and $V=e_V(V_i)$.
		Define 
		\[C_X=\{c\in\bbF_2^X:c|_{X\setminus Y}=0,\quad c\circ e_Y\in D_i\}.\]
		This is a linear code isomorphic to $D_i$. Hence
		\[\dim C_X\ge\frac{\rho_0}{B_1}M,\qquad d_\triangle(c,c')\ge\frac{\delta_0}{B_1}\quad(c\ne c'\text{ in }C_X).\]
		
		We apply Lemma~\ref{lem:permutationtests} to the disjoint subsets $Y,V\subseteq X$ just chosen, with $q_0=r^2$, $d_0=4,$ and query maps $y_j:V\to Y$ given by
		\[y_j(e_V(g))=e_Y(y_{i,j}(g))=e_Y([\beta_i(u_j),g,\beta_i(v_j)]),\qquad 1\le j\le q_0,\]
		for $g\in V_i$, and Boolean predicates $Q_{e_V(g)}=Q$ (for $g\in V_i$).
		Since $e_Y,e_V$ are injective, these query maps have fibres
		of size at most four, as required.
		
		For $w\in\bbF_2^X$, the rejected tests in this application of the lemma form the set
		\[R(w)=\{v\in V:Q_v(w(y_1(v)),\ldots,w(y_{q_0}(v)))=0\}=e_V\bigl(R_i(w\circ e_Y)\bigr).\]
		The lemma therefore provides $q=1+4r^2$ permutations $\sigma_1,\ldots,\sigma_q$ of $X$ and Boolean functions $P_x:\bbF_2^q\to\{0,1\}$ such that
		\[\operatorname{Bad}_X(w)=\{x\in X\setminus Y:w(x)=1\}\cup R(w).\]
		If $c\in C_X$, the first set is empty because $c$ vanishes outside $Y$, and the second is empty because $c\circ e_Y\in D_i$. Thus every codeword passes every test.
		
		Finally, for $w\in\bbF_2^X$, let
		\[u=|\{x\in X\setminus Y:w(x)=1\}|,\qquad v=|R(w)|,\qquad N=|\operatorname{Bad}_X(w)|.\]
		The union identity gives $u,v\le N$, even if the two rejection sets overlap. Moreover, $v=|R_i(w\circ e_Y)|$. Since $m_i\le r^2h_i$, we obtain
		\[\begin{aligned}
			\dist_\triangle(w,C_X)&=\frac{u}{M}
			+\frac{m_i}{M}\dist_{Y_i}(w\circ e_Y,D_i)\\
			&\le\frac{u}{M}+\frac{m_i v}{\kappa_0h_iM}\\
			&\le\left(1+\frac{r^2}{\kappa_0}\right)\frac{N}{M}.
		\end{aligned}\]
		Taking
		\[\rho=\frac{\rho_0}{B_1},\qquad \delta=\frac{\delta_0}{B_1},\qquad L=1+\frac{r^2}{\kappa_0},\qquad q=1+4r^2\]
		proves the lemma.
		
	\end{proof}
	
	\section{Inner automorphisms from linear codes}\label{sec:diagonal}
	
	Fix a non-principal ultrafilter $\cW$
	on $\bbN$ that is rigid for $t^{\mathrm{ind}}_1$-incidence structures and transport it to the set of primes along the increasing enumeration of the prime numbers.
	We denote this push-forward ultrafilter by $\Uf$.

	\subsection{Diagonal preservation}
	We first recall relevant results obtained by Hayes--Kunnawalkam
	Elayavalli (\cite{HKE}) on extension of automorphisms of $S_{\Uf}$ to
	the corresponding von Neumann algebra and on preservation of the diagonal
	under this extension. Let
	$M_{\Uf}:=\prod_{\Uf}(M_{|K_p|}(\bbC),\tr_{|K_p|})$ be the tracial
	von Neumann algebra ultraproduct, and view
	$S_{\Uf}=\prod_{\Uf}(\Sym(K_p),d_H)$ as a subgroup of the unitary
	group of $M_{\Uf}$ through permutation matrices. Let
	$D_{\Uf}:=\prod_{\Uf}\ell^\infty(K_p)\subseteq M_{\Uf}$ be the Loeb
	diagonal. Its projection lattice is the Loeb measure algebra
	\[
	\B=\left(\prod_p\pow(K_p)\right)/\cN_{\Uf},
	\]
	where $\cN_{\Uf}$ is the ideal of all sequences $(A_p)_p$ satisfying
	$
	\lim_{\Uf}\frac{|A_p|}{|K_p|}=0.
	$
	We write elements of $\B$ as $[A_p]_{\Uf}$, and the Loeb measure of $[A_p]_{\Uf}$ is given by
	\[
	\mu([A_p]_{\Uf})=\lim_{\Uf}\frac{|A_p|}{|K_p|}.
	\]
	Note that there is a natural action of $S_{\Uf}$ on $\B$ given by
	$[s_p]_{\Uf}\cdot[A_p]_{\Uf}=[s_p(A_p)]_{\Uf}$.
	
	\begin{proposition}[Hayes--Kunnawalkam Elayavalli]\label{prop:diagonal}
		Let $\Phi\in\Aut(S_{\Uf})$. Then $\Phi$ extends uniquely to a
		trace-preserving $*$-automorphism
		\[
		\Phi_*:W^*(S_{\Uf})\to W^*(S_{\Uf}).
		\]
		Moreover, $\Phi_*(D_{\Uf})=D_{\Uf}$. Consequently, $\Phi$ induces a
		measure-preserving automorphism $\widehat\Phi\in\Aut(\B,\mu)$ such that
		\begin{equation}\label{eq:cov}
			\widehat\Phi(s\cdot A)=\Phi(s)\cdot\widehat\Phi(A)
			\qquad(s\in S_{\Uf},\ A\in\B).
		\end{equation}
	\end{proposition}
	\begin{proof}
		This follows from Hayes--Kunnawalkam Elayavalli
		\cite[Lemmas 3.1--3.3]{HKE}. Their Lemma 3.1 shows that every
		automorphism of a universal sofic group extends uniquely to a
		trace-preserving $*$-automorphism of the von Neumann algebra generated
		by the group. Their Lemma 3.2 shows that the Loeb diagonal is contained
		in this von Neumann algebra, $D_{\Uf}\subseteq W^*(S_{\Uf})$, and
		their Lemma 3.3 shows that the extended automorphism preserves
		$D_{\Uf}$ and its trace.
		
		To match their indexing, restrict to the member of $\Uf$ on which
		$p\ne3$ has one fixed residue modulo $3$. On this set the function
		\[
		p\to |K_p|=
		\frac{p^3(p^2-1)(p^3-1)}{\gcd(3,p-1)}
		\]
		is injective. Its push-forward of $\Uf$ is a non-principal ultrafilter
		on $\bbN$. Restriction to its image, and arbitrary extension at the
		other indices, identify the symmetric-group ultraproduct and its
		diagonal with the ones used here. On diagonal projections the
		identification follows from
		$\|\one_A-\one_B\|_2^2=|A\D B|/|K_p|$; every diagonal projection
		has indicator representatives, by rounding self-adjoint representatives
		at $1/2$.
		
		Thus $\Phi_*$ restricts to a trace-preserving automorphism of the
		abelian von Neumann algebra $D_{\Uf}$. Further restricting to diagonal projections gives
		a measure-preserving automorphism $\widehat\Phi$ of $\B$. If
		$A\in\B$ and $\one_A\in D_{\Uf}$ denotes the corresponding projection,
		then $\one_{s\cdot A}=s\one_A s^{-1}$. Therefore
		\[
		\one_{\widehat\Phi(s\cdot A)}
		=\Phi_*(s\one_A s^{-1})
		=\Phi(s)\Phi_*(\one_A)\Phi(s)^{-1}
		=\one_{\Phi(s)\cdot\widehat\Phi(A)}.
		\]
	\end{proof}
	
	\begin{notation}
		For a nonempty finite set $X$, let $\cA_X$ be the two-sorted continuous structure with sorts
		\[
		\bigl(\Sym(X),d_H\bigr),\qquad
		\bigl(\pow(X),d_\triangle\bigr),
		\]
		where both metrics use normalization by $|X|$. Its language
		$\cL$ contains symbols for the group operations, the Boolean operations
		and constants, the normalized measure $\mu$, and the natural action
		$\Sym(X)\times\pow(X)\to\pow(X)$.
		All these symbols have continuity moduli independent of $X$;
		for example,
		\[
		d_\triangle(gA,hB)\le d_H(g,h)+d_\triangle(A,B).
		\]
	\end{notation}
	We will often identify subsets of $X$ with their indicators in $\bbF_2^X$.
	(Note that under this identification, vector addition corresponds to symmetric difference.) We start from the following setup.
	
	\begin{notation}
		Let $(p_n)_n$ enumerate the primes increasingly, let $\cW$ be the
		pullback of $\Uf$ to $\bbN$, and put $X_n=K_{p_n}$ and $M_n=|X_n|$. Let $\cM$ be the metric ultraproduct structure defined by
		\[
		\cM=\metprod\cA_{X_n},
		\]
		its two sorts are $S=S_{\Uf}$ and $\B$. Also fix $\Phi\in\Aut(S)$ and put $T=\widehat\Phi$.
	\end{notation}
	
	Since $\Phi$ preserves $d_H$ by \cite[Theorem 4.1]{Paunescu}, Proposition~\ref{prop:diagonal} says
	exactly that
	\[
	\alpha=(\Phi,T)\in\Aut_{\cL}(\cM).
	\]
	In particular, $\alpha$ preserves every continuous formula, with
	parameters transported by $\alpha$.
	
	We use the usual model-theoretic convention that a nonempty closed
	set $D$ in a sort is definable over parameters if its distance
	predicate is definable over those parameters. In all applications
	below, the distance predicate is given by a single formula with a
	fixed finite parameter tuple. Continuous \los's theorem then gives
	\[
	\varphi^{\cM}([x_n]_n;[\bar a_n]_n)
	=\lim_{n\to\cW}\varphi^{\cA_{X_n}}(x_n;\bar a_n).
	\]
	Moreover, if $\varphi^\cM(x;\bar a)=\dist(x,D)$, then
	$\varphi^\cM(x;\alpha\bar a)=\dist(x,\alpha D).$
	
	\subsection{Uniformly definable codes}
	
	Towards eventually proving that $\Phi$ is inner, we can now bring into play the codes from Section~\ref{sect:codes}  by first noting that these are uniformly definable in the structures $\cA_X$.
	
	\begin{lemma}
		\label{lem:definablecodes}
		There are constants $\rho,\delta>0$ and a continuous
		$\cL$-formula $\varphi(w;\bar z)$, with $w$ in the
		Boolean sort and $\bar z$ a fixed finite tuple of variables in
		the two sorts, such that for every sufficiently large finite set
		$X$ there are parameters $\bar a_X$ in $\cA_X$ and a
		binary linear code $C_X\le\bbF_2^X$ satisfying
		\[
		\dim_{\bbF_2} C_X\ge\rho|X|,
		\qquad d_\triangle(c,c')\ge\delta
		\quad(c\ne c'\text{ in }C_X),
		\]
		and
		\begin{equation}\label{eq:definable-code-distance}
			\varphi^{\cA_X}(w;\bar a_X)
			=\dist_\triangle(w,C_X)
			\qquad(w\subseteq X).
		\end{equation}
		In particular, these codes form a uniformly definable family with
		parameters, with uniformly positive separation and positive rate.
	\end{lemma}
	
	\begin{proof}
		Take the data of Lemma~\ref{lem:codes}.
		For every Boolean function $P:\bbF_2^q\to\{0,1\}$ put $A_P=\{x\in X:P_x=P\}$. 
		Use the permutations $\sigma_1,\ldots,\sigma_q\in\Sym(X)$ of Lemma~\ref{lem:codes} and the $2^{2^q}$ sets $A_P$ as the
		parameter tuple $\bar a_X$.
		
		For  $B_1,\ldots,B_q\subseteq X$, put
		\[
		\tau_P(B_1,\ldots,B_q)
		=\bigcup_{\substack{\varepsilon\in\bbF_2^q\\P(\varepsilon)=0}}
		\bigcap_{j=1}^q B_j^{\varepsilon_j},
		\qquad B^1=B,\quad B^0=X\setminus B.
		\]
		Now $\frac{|\operatorname{Bad}_X(w)|}{|X|}$ can be expressed through the following quantifier-free
		$\cL$-predicate:
		\[
		\varepsilon_q(w;\bar a_X)
		=\mu\left(
		\bigcup_{P\in\cT_q}
		\bigl(A_P\cap
		\tau_P(\sigma_1^{-1}w,\ldots,\sigma_q^{-1}w)\bigr)
		\right)
		=\frac{|\operatorname{Bad}_X(w)|}{|X|}.
		\]
		The Boolean expression and its parameter arity depend only on $q$.
		Lemma~\ref{lem:errorbound} and \eqref{eq:test} now show that the
		single formula
		\begin{equation}\label{eq:code-distance-formula}
			\varphi(w;\bar z)
			=\inf_u\min\{1,d_\triangle(w,u)+L\varepsilon_q(u;\bar z)\}
		\end{equation}
		has property \eqref{eq:definable-code-distance}. The rate and
		separation are those of Lemma~\ref{lem:codes}.
	\end{proof}
	
	Apply Lemma~\ref{lem:definablecodes} to $X_n$, and write (for all sufficiently large $n$)
	$C_n=C_{X_n}$ and $\bar a_n=\bar a_{X_n}$.
	
	Let $C\subseteq\B$ be the set $\{  [c_n]_n\colon  (c_n)_n \in\prod_nC_n\}$. Uniform separation identifies $C$ with
	$\algprod C_n$ and makes it closed. If $\bar a=[\bar a_n]$, then
	continuous \los's theorem and coordinatewise nearest points give
	\begin{equation}\label{eq:limit-code-distance}
		\varphi^{\cM}(w;\bar a)
		=\dist_\triangle(w,C).
	\end{equation}
	
	\begin{lemma}
		\label{lem:target}
		There are nonempty finite sets $C'_n\subseteq\pow(X_n)$,
		separated by $\delta/2$, such that the map $\algprod C'_n\to T(C)$, sending an element of $\algprod C_n$ represented by a sequence in $\prod_n C'_n$ to the element of $\B$ that is represented by the same sequence, is a bijection.
	\end{lemma}
	
	\begin{proof}
		Since $\alpha=(\Phi,T)$ is an automorphism of $\cM$,
		\eqref{eq:limit-code-distance} gives
		\[
		\varphi^{\cM}(w;\alpha\bar a)
		=\varphi^{\cM}(T^{-1}w;\bar a)
		=\dist_\triangle(w,T(C)).
		\]
		Because $T$ is an isometry of $\B$
		the set $T(C)$ is again $\delta$-separated. Apply
		Lemma~\ref{lem:discrete} to this distance formula.
	\end{proof}

	\subsection{Definable field sorts}
	
	For $g\in K_{p_n}=X_n$, write
	$\ell_g(x)=gx$ and $\rho_g(x)=xg^{-1}$, and put
	$R_n=\{\rho_g:g\in K_{p_n}\}$. We first obtain a uniform distance
	estimate for $R_n$.
	
	\begin{lemma}\label{lem:kazhdan-distance}
		There are a finite generating Kazhdan set $Q\subseteq\SL_3(\bbZ)$ and
		a constant $C>0$ such that, writing $\bar q_n$ for the image of
		$q\in Q$ in $K_{p_n}$, one has
		\begin{equation}\label{eq:kaz}
			\dist_H(v,R_n)
			\le C\max_{q\in Q}
			d_H(v\ell_{\bar q_n},\ell_{\bar q_n}v)
			\qquad(v\in\Sym(X_n)).
		\end{equation}
	\end{lemma}
	
	\begin{proof}
		Choose a finite generating Kazhdan set with constant $\kappa>0$
		for $\SL_3(\bbZ)$ \cite{Kazhdan}, and set $C=2/\kappa^2$.
		The reduction maps onto $K_{p_n}$ are surjective, since elementary
		matrices generate $\SL_3(\bbF_{p_n})$.
		
		Fix $n,v$ and put $f(x)=x^{-1}v(x)$. Let $\xi(x)$ be the standard
		basis vector indexed by $f(x)$ in $\ell^2(K_{p_n})$, regarded as a
		vector in $L^2(X_n;\ell^2(K_{p_n}))$ with probability normalization
		on $X_n$. Let $\SL_3(\bbZ)$ act by left translation on the argument
		$x$. Its invariant subspace consists of constant functions. If
		$p_g$ is the fraction of $x$ with $f(x)=g$, then
		\[
		\dist(\xi,\mathrm{Inv})^2
		=1-\sum_g p_g^2
		\ge1-\max_g p_g
		=\dist_H(v,R_n).
		\]
		By bounding $\dist(\xi,\mathrm{Inv})^2$ using the Kazhdan inequality
		we now get \eqref{eq:kaz}.
	\end{proof}
	
	For $a\in\bbF_{p_n}$ and $i\ne j$, let $u_{ij}(a)$ denote the
	projective class of $I+aE_{ij}$. Put
	\[
	e_n(a)=\rho_{u_{12}(a)},
	\qquad
	D_n^0=\{e_n(a):a\in\bbF_{p_n}\}.
	\]
	The set $D_n^0$ is $1$-separated, since distinct right translations
	disagree at every point of $X_n$.
	
	\begin{lemma}\label{lem:root-definable}
		There are a fixed continuous formula $\psi(v;\bar z)$ in the language of groups, fixed terms in the language of groups for the constants and operations in the ring language $(+,-,\cdot,0,1)$, and finite
		parameter tuples $\bar a_n$ such that
		\[
		\psi_n(v;\bar a_n)=\dist_H(v,D_n^0)
		\qquad(v\in\Sym(X_n)).
		\]
		With the ring operations given by these terms, $e_n$ is a field
		isomorphism from $\bbF_{p_n}$ onto $D_n^0$.
	\end{lemma}
	
	\begin{proof}
		The simultaneous centralizer in $R_n$ of
		$\rho_{u_{13}(1)}$ and $\rho_{u_{32}(1)}$ is $D_n^0$.
		Indeed, if an $\SL_3$ lift $A$ commutes projectively with a
		transvection $u$, then $AuA^{-1}=\zeta u$ for a central scalar
		$\zeta$; comparison of eigenvalues gives $\zeta=1$.
		Commutation with $E_{13}$ forces
		$a_{21}=a_{31}=a_{32}=0$ and $a_{11}=a_{33}$.
		Commutation with $E_{32}$ also forces
		$a_{13}=a_{23}=0$ and $a_{33}=a_{22}$.
		Thus $A=tI+zE_{12}$, and $\det A=1$ gives $t^3=1$.
		Its projective class is $u_{12}(z/t)$, as required.
		
		Let $\chi_n(v)$ be the maximum of the commutation defects with
		the left generators $\ell_{\bar q_n}$, $q\in Q$, and with the two
		right transvections just displayed. This is the coordinate
		interpretation of a fixed formula with finitely many group parameters.
		For $K_0=2C+1$, one has
		\begin{equation}\label{eq:root}
			\dist_H(v,D_n^0)\le K_0\chi_n(v).
		\end{equation}
		To see this, choose a nearest $r\in R_n$ to $v$.
		Equation~\eqref{eq:kaz} gives $d_H(v,r)\le C\chi_n(v)$, so each
		of the two right commutation defects of $r$ is at most
		$K_0\chi_n(v)$. If this bound is less than 1, both defects
		vanish because $R_n$ is $1$-separated. Then $r\in D_n^0$ and
		\eqref{eq:root} follows. If the bound is at least 1, the same
		inequality follows from the diameter bound.
		Since $\chi_n$ vanishes on $D_n^0$, Lemma~\ref{lem:errorbound} gives
		the fixed distance formula
		\[
		\psi_n(v;\bar a_n)
		=\inf_z\min\{1,d_H(v,z)+K_0\chi_n(z)\}
		=\dist_H(v,D_n^0).
		\]
		
		Addition on $D_n^0$ is group multiplication, additive negation is
		group inversion, and the interpretations of 0 and 1 are the identity and $e_n(1)$.
		To obtain field multiplication, choose signed permutation matrices
		$A_0,B_0\in\SL_3(\bbZ)$ satisfying
		\[
		\begin{array}{lll}
			A_0e_1=e_1,&A_0e_2=e_3,&A_0e_3=-e_2,\\
			B_0e_1=e_3,&B_0e_2=e_2,&B_0e_3=-e_1.
		\end{array}
		\]
		Then $A_0E_{12}A_0^{-1}=E_{13}$ and
		$B_0E_{12}B_0^{-1}=E_{32}$. Write
		$s_n=\rho_{\overline{A_0}}$ and $t_n=\rho_{\overline{B_0}}$.
		With $[x,y]=xyx^{-1}y^{-1}$, the identity
		\[
		[u_{13}(a),u_{32}(b)]=u_{12}(ab)
		\]
		shows that field multiplication is the group word
		\[x\mathbin{\odot}y=[s_nxs_n^{-1},t_nyt_n^{-1}].\]
		Include $s_n,t_n,e_n(1)$ in the parameter tuple $\bar a_n$.
		All the formulas and terms are now independent of $n$.
	\end{proof}
	
	\begin{lemma}\label{lem:indices}
		For each $\Phi\in\Aut(S)$ there are maps
		$h_n:\bbF_{p_n}\to\Sym(X_n)$ such that
		\[
		\Phi([e_n(a_n)])=[h_n(a_n)]
		\qquad\text{for every }(a_n)\in\prod_n\bbF_{p_n}.
		\]
	\end{lemma}
	
	\begin{proof}
		View $D=\algprod D_n^0$ as a $1$-separated subset of $S$. Then
		\[
		\dist_H([v_n],D)
		=\lim_{n\to\cW}\dist_H(v_n,D_n^0)
		=\psi([v_n];\bar a),
		\qquad \text{for }\bar a=[\bar a_n].
		\]
		Because $\Phi$ is an isometric group automorphism, the transported
		formula $\psi(v;\Phi(\bar a))$ is the actual distance to
		$D'=\Phi(D)$. Choose a single coordinate representative tuple
		for $\Phi(\bar a)$ and use it in both the distance formula and all
		the ring terms. The transported terms make $\Phi|_D$ a field
		isomorphism onto $D'$.
		
		Apply Lemmas~\ref{lem:discrete} and~\ref{lem:discrete-operations}.
		They give finite sets $E_n'\subseteq\Sym(X_n)$, separated by
		$1/2$, and ring-language structures on them whose ordinary
		ultraproduct is the field~$D'$, with its specified operations.
		The (discrete)
		\los\ theorem makes these structures fields on one member of $\cW$.
		%Replace the remaining structures by $\bbF_3$.
		
		The specified map
		\[
		\algprod\bbF_{p_n}\to\algprod E_n',
		\qquad [a_n]\mapsto\Phi([e_n(a_n)]),
		\]
		where the target is identified with $D'$, is a field isomorphism.
		Because $\cW$ is rigid for finite fields, this isomorphism is induced on a member of $\cW$ by
		coordinate field isomorphisms. Compose
		these field isomorphisms with the inclusions $E_n'\subseteq\Sym(X_n)$ to obtain $h_n$ for all $n$ in a member of $\cW$.
		Define $h_n$ arbitrarily at the remaining indices. These maps have
		the asserted property.
	\end{proof}
	
	\subsection{Showing that $T$ is of product form on $C$}
	In this subsection we will show that the restriction of $T$ to $C\subseteq \cB$ is induced by maps $f_n\colon C_n\to \pow(X_n)$ by using that $\cW$ is rigid for $t^{\mathrm{ind}}_1$-incidence structures. 
	Put
	\[
	k_n=\min\{p_n,\max\{1,\lfloor(\log_2 M_n)/10\rfloor\}\}.
	\]
	Then $k_n\to\infty$ and $2^{k_n}k_n/\sqrt{M_n}\to0$. Fix distinct
	$a_{n,1},\ldots,a_{n,k_n}\in\bbF_{p_n}$ and put $g_{n,i}=e_n(a_{n,i})$.
	
	\begin{lemma}\label{lem:mask}
		For every $(A_1,\ldots,A_{k_n})\in\pow(X_n)^{k_n}$, there
		are subsets $P,Q,E$ of $X_n$ and a permutation $v$ of $X_n$ such that
		\[
		A_i=(g_{n,i}P)\D v(g_{n,i}Q)\quad\text{off }E
		\qquad(1\le i\le k_n)
		\]
		and
		$|E|/M_n\le 2^{k_n}k_n/\sqrt{M_n} \to 0.$
	\end{lemma}
	
	\begin{proof}
		Suppress $n$ and write $X =X_n$, $k=k_n$, $M=M_n$. Choose $P,Q$ by independent
		fair coin flips at each point. Form two maps $X \to \{0,1\}^k$,
		\[
		F_P: x\mapsto
		\bigl(\one_{A_i}(x)+\one_P(g_i^{-1}x)\bigr)_{i=1}^k,
		\qquad
		F_Q:	x\mapsto
		\bigl(\one_Q(g_i^{-1}x)\bigr)_{i=1}^k,
		\]
		using binary addition. For each $u \in \{0,1\}^k$ and $x \in X$, both events $F_P(x) = u$ and $F_Q(x) = u$ occur with probability $2^{-k}$, because $g_1^{-1}x,\ldots,g_k^{-1}x$ are distinct. 
		
		Fix $u \in \{0,1\}^k$. Consider the random variable $Z_u = |\{ x\in X\colon F_P(x)=u   \}|$
		and note that $Z_u$ has expectation $M2^{-k}$
		and variance at most $Mk^2$. Indeed, the indicator random variables $\one_{F_P(x)=u}$ and $\one_{F_P(x')=u}$ are
		independent whenever $\{g_i^{-1}x\colon 1\le i\le k\}$ and $\{g_j^{-1}x\colon 1\le i\le k\}$ are disjoint.
		For a given $x$, an overlap requires $x'=g_jg_i^{-1}x$ for some $i,j$,
		so at most $k^2$ covariances per $x$ can contribute, each of absolute
		value at most one. 
		
		Consequently, after using Cauchy-Schwartz / Jensen and summing over all possible $u \in \{0,1\}^k$ we find:
		\[\bbE \sum_{u\in\{0,1\}^k} | \frac{Z_u}{M}- 2^{-k} |\leq  \sum_{u\in\{0,1\}^k}\frac{\sqrt{\textrm{Var}(Z_u)}}{M}\leq \frac{2^kk}{\sqrt{M}}.  \]
		Precisely the same estimate works for the random variable $|\{ x\in X\colon F_Q(x)=u \}|$ in place of $\frac{Z_u}{M}$. It follows that there exist $P,Q \subseteq X$ such that for the corresponding empirical distributions
		\[ \mu_P(u)=\frac{1}{M}|\{ x\in X\colon F_P(x)=u  \}| \text{ and }\mu_Q(u)=\frac{1}{M}|\{ x\in X\colon F_Q(x)=u  \}|\]  
		$(u \in \{0,1\}^k),$ we have
		\[1-\sum_{u\in\{0,1\}^k}\min(\mu_P(u),\mu_Q(u))
		=\frac{1}{2}\sum_{u\in\{0,1\}^k} |\mu_P(u)-\mu_Q(u)|\leq\frac{2^kk}{\sqrt{M}}. \]
		
		For each $u$, match as many points in the $u$-fiber of the map $F_Q$ as
		possible to points in the $u$-fiber of the map $F_P$, then complete the matching
		to a permutation $v$. The unmatched fraction of $X$ is now exactly $1-\sum_{u\in\{0,1\}^k}\min(\mu_P(u),\mu_Q(u))$ (the total
		variation distance between $\mu_P$ an $\mu_Q$). Hence, we can choose as $E$ the set of all $x \in X$ that remain unmatched. Now for every $x \in X \setminus E$ we have $F_P(x) = F_Q(v^{-1}x)$.  Comparing the $i$th
		bits gives
		\[
		\one_{A_i}(x)
		=\one_{g_iP}(x)+\one_{v(g_iQ)}(x)
		\qquad(1\le i\le k),
		\]
		as required.
	\end{proof}
	
	\begin{proposition}\label{prop:lists}
		For every $((A_{n,i})_{1\le i\le k_n})_n \in \prod_n \pow(X_n)^{k_n}$ there exists $((B_{n,i})_{1\le i\le k_n})_n \in \prod_n \pow(X_n)^{k_n}$ such that
		\begin{equation}\label{eq:allslots}
			T([A_{n,i_n}])=[B_{n,i_n}]
			\qquad\text{for every choice of }1\le i_n\le k_n.
		\end{equation}
		The same assertion holds for $T^{-1}$ with the same $k_n$.
	\end{proposition}
	
	\begin{proof}
		Choose $P_n,Q_n,v_n$ by Lemma~\ref{lem:mask}. Choose representatives
		$P'_n,Q'_n,v'_n$ of $T([P_n])$, $T([Q_n])$ and $\Phi([v_n])$,
		respectively. Use the maps $h_n$ of Lemma~\ref{lem:indices} to set
		\[
		B_{n,i}
		=h_n(a_{n,i})P'_n
		\ \D\
		v'_n\bigl(h_n(a_{n,i})Q'_n\bigr).
		\]
		To see that these choices have the asserted properties, fix any sequence of indices $(i_n)_n$ with $1\leq i_n\leq k_n$, note that
		Lemma~\ref{lem:mask} gives an exact identity in $\B$ and apply $T$
		and use \eqref{eq:cov} and Lemma~\ref{lem:indices} at the sequence
		$(a_{n,i_n})_n$ to obtain \eqref{eq:allslots}.
		
		The same argument applies independently to
		$(\Phi^{-1},T^{-1})$.
	\end{proof}
	
	We can now identify two ultraproduct $t^{\mathrm{ind}}_1$-incidence structures that will allow us to apply the property of $\cW$ that it is rigid for $t^{\mathrm{ind}}_1$-incidence structures.
	
	\begin{notation}
		For a finite set $D$, write $[D]^{\le k}$ for its subsets of cardinality at most~$k$.
		Fix $C'_n\subseteq\pow(X_n)$ as in Lemma~\ref{lem:target}. Hence, we have now that $C_n,C'_n\subseteq\pow(X_n)$ are nonempty finite
		sets that are (with respect to $d_\triangle$) uniformly separated on a member of $\cW$, and $\algprod C_n = C$, $\algprod C'_n = T(C)$.
		With the
		integers $k_n$ from Proposition~\ref{prop:lists}, form the finite
		$\cL_{inc}$-structures
		\[
		\cI_n=(C_n,[C_n]^{\le k_n},{\in}),\qquad\cI'_n=(C'_n,[C'_n]^{\le k_n},{\in}).
		\]
	\end{notation}
	
	\begin{lemma}
		\label{lem:incidence-extension}
		$T|_C: \algprod C_n \to \algprod C'_n$, extends uniquely to an isomorphism
		\[\algprod\cI_n\to\algprod\cI'_n.\]
	\end{lemma}
	
	\begin{proof}
		Note first that in both ultraproducts $\algprod\cI_n$ and $\algprod\cI'_n$, an element $[L_n]$ of the second
		sort is determined by the set of elements of the the first sort that are incident with it. It follows that the sought extension is unique if it exists.
		For an element $[L_n]_n$ of the the second sort in $\algprod\cI_n$ we need to define its image. If $L_n = \emptyset$ on an element of $\cW$, send $[L_n]_n$ to the element of $\algprod\cI'_n$  represented by the sequence that is constantly $\emptyset$. Suppose now that the $L_n$ are nonempty on a member of $\cW$, we can then assume as well that $L_n \neq \emptyset$ for all $n$. Enumerate
		the elements of each $L_n$, repeating entries as necessary, as
		$c_{n,1},\ldots,c_{n,k_n}\in C_n$. Proposition~\ref{prop:lists} gives
		$b_{n,i}\subseteq X_n$ such that
		\begin{equation}\label{Tb}
			T([c_{n,i_n}])=[b_{n,i_n}]
			\qquad(1\le i_n\le k_n).
		\end{equation}
		Consequently,
		\[
		\max_{i\le k_n}\dist_\triangle(b_{n,i},C'_n)
		\to_{\cW}0.
		\]
		For each $b_{n,i}$ pick a nearest $c'_{n,i}\in C'_n$, and put
		$L'_n=\{c'_{n,i}:1\le i\le k_n\} \in [C'_n]^{\leq k_n}$. By (\ref{Tb}) we have that for every element $b$ of $\algprod\cI'_n$ of the first sort:
		\[\begin{aligned} b &\text{ is incident with }[L'_n]_n\Leftrightarrow \\
			& b=T(a)\text{ for some element }a\text{ of }\algprod\cI_n \text{ of the first sort that is incident with }[L_n]_n.  \end{aligned}\]
		Applying the same construction
		to $T^{-1}$, using the inverse assertion of
		Proposition~\ref{prop:lists}, gives its inverse. Thus the resulting
		map is an incidence isomorphism.
	\end{proof}
	
	\begin{proposition}\label{prop:codelift}
		There are maps $f_n:C_n\to\pow(X_n)$ such that
		\begin{equation*}
			T([c_n])=[f_n(c_n)]
			\qquad\text{for every }(c_n)_n\in\prod_nC_n.
		\end{equation*}
	\end{proposition}
	
	\begin{proof}
		Since $k_n \to \infty$ as $n\to \infty$, it is clear that $\algprod\cI_n$ is a $t^{\mathrm{ind}}_1$-incidence structure.   
		But $\cW$ is rigid for $t^{\mathrm{ind}}_1$-incidence structures, so the isomorphism of
		Lemma~\ref{lem:incidence-extension} is given by coordinate isomorphisms on a member of $\cW$. Their restrictions
		to the first sort are bijections $f_n:C_n\to C'_n$ inducing exactly
		$T|_C$.
	\end{proof}
	
	\subsection{Finite Boolean stability}
	
	We next need a finite stability argument for maps between finite power set Boolean algebras.
	
	We use Farah's stability theorem for approximate Boolean homomorphisms~\cite{FarahApprox}; see also \cite[Sections~5.1 and~5.3]{FGVVCoronaRigidity}.
	Its finite counting-measure case says that, uniformly in the finite
	nonempty sets $I$ and $J$, a map $H:\pow(I)\to\pow(J)$ whose defects for the Boolean signature $(\D,\cap,0,1)$ are at most $\varepsilon$ is uniformly within
	$\omega(\varepsilon)$ of a Boolean ring homomorphism, where $\omega(\varepsilon)\to0$ as $\epsilon\to0$.
	Here all errors are measured by $|A\D B|/|J|$ in $\pow(J)$.
	A Boolean ring homomorphism preserves $\D$ and $\cap$; we do not
	require it to preserve the maximum element.
	
	\begin{lemma}\label{lem:boolean}
		Let $I_n,J_n\subseteq X_n$ satisfy $|I_n|=|J_n|$ and
		$\lim_{\cW}|I_n|/M_n>0$. Suppose that maps
		$H_n:\pow(I_n)\to\pow(J_n)$ induce a
		measure-preserving Boolean algebra isomorphism from the ideal
		under $I=[I_n]$ in $\metprod \pow(X_n)$ onto the ideal under $J=[J_n]$ in $\metprod \pow(X_n)$.
		Then some $u\in S$ induces this isomorphism on the whole ideal
		under $I$.
	\end{lemma}
	
	\begin{proof}
		The defects of $H_n$ for each Boolean operation and constant tend
		uniformly to zero along $\cW$, in the ambient metric
		$d_n(A,B)=|A\D B|/M_n$. Indeed, otherwise a sequence of inputs
		witnessing a positive defect would contradict the corresponding
		identity in the induced isomorphism.
		Since $|J_n|/M_n$ is bounded away from zero on a member of $\cW$,
		the same holds after normalizing by $|J_n|$.
		Farah's stability theorem for approximate Boolean
		homomorphisms~\cite{FarahApprox} therefore supplies Boolean ring homomorphisms
		$F_n:\pow(I_n)\to\pow(J_n)$ such that
		\[
		r_n:=\sup_{A\subseteq I_n}d_n\bigl(H_n(A),F_n(A)\bigr)
		\to_{\cW}0.
		\]
		We work on this member of $\cW$ and make arbitrary choices at the
		other indices.
		
		Put $E_n=F_n(I_n)$. Finite Boolean duality gives a map
		$\pi_n:E_n\to I_n$ with $F_n(A)=\pi_n^{-1}(A)$ for every
		$A\subseteq I_n$. Let $K_n=I_n\setminus\pi_n(E_n)$.
		Since $F_n(K_n)=\varnothing$, we have
		$[H_n(K_n)]=0$. Injectivity of the induced isomorphism now gives
		$[K_n]=0$, that is,
		\[
		|K_n|/M_n\to_{\cW}0.
		\]
		
		Choose one point from each nonempty fiber of $\pi_n$, and let
		$R_n\subseteq E_n$ be the set of chosen points. Since
		$|I_n|=|J_n|$, we have $|J_n\setminus R_n|=|K_n|$.
		Thus $\pi_n|_{R_n}$ extends to a bijection
		$\tau_n:J_n\to I_n$ by mapping $J_n\setminus R_n$
		bijectively onto $K_n$.
		For every $A\subseteq I_n$,
		\[
		F_n(A)\D\tau_n^{-1}(A)\subseteq J_n\setminus R_n.
		\]
		Extend the bijection $\tau_n^{-1}:I_n\to J_n$ to a permutation
		$u_n$ of $X_n$. Then
		\[
		\sup_{A\subseteq I_n}d_n\bigl(H_n(A),u_nA\bigr)
		\le r_n+\frac{|K_n|}{M_n}\to_{\cW}0.
		\]
		Consequently $u=[u_n]\in S$ induces the prescribed isomorphism.
	\end{proof}
	
	\subsection{Concluding the proof}
	
	\begin{lemma}
		\label{lem:information-set}
		Let $C_n\le\bbF_2^{X_n}$ be binary linear codes with
		$\dim C_n\ge\rho M_n$ on a member of $\cW$, for some $\rho>0$.
		Suppose maps $f_n:C_n\to\pow(X_n)$ satisfy
		\[
		T([c_n])=[f_n(c_n)]
		\qquad((c_n)_n\in\prod_n C_n).
		\]
		Then there are $I\in\B$ with $\mu(I)\ge\rho$ and $u\in S$ such
		that $T(A)=uA$ for every $A\le I$.
	\end{lemma}
	
	\begin{proof}
		Choose an information set $I_n\subseteq X_n$ for each code, i.e.\ a set $I_n\subseteq X_n$ such that
		restriction $\upharpoonright_{I_n}$ is a linear bijection $C_n\to\bbF_2^{I_n}$. Such a set
		is obtained from linearly independent columns of a generator matrix,
		and $|I_n|=\dim C_n$. Let $b_n$ be the inverse of the restriction to $I_n$ and
		put $I=[I_n]$, so $\mu(I)\ge\rho$.
		
		Set $J=T(I)$. Since $\mu(J)=\mu(I)$, representatives $J_n$ can
		be chosen with $|J_n|=|I_n|$, by changing $o_{\cW}(M_n)$ points
		of any representatives. For $A\subseteq I_n$, define
		\[
		H_n(A)=J_n\cap f_n(b_n(\one_A)).
		\]
		For every sequence $(A_n)_n$ with $A_n\subseteq I_n$, the codeword
		$c_n=b_n(\one_{A_n})$ satisfies $c_n\cap I_n=A_n$. Consequently,
		\[
		[H_n(A_n)]=T(I)\cap T([c_n])=T([A_n]).
		\]
		Thus $H_n$ induces $T$ on the entire ideal below $I$. 
		Lemma~\ref{lem:boolean} supplies the required $u$. 
	\end{proof}
	
	\begin{lemma}
		\label{lem:local-global}
		Suppose that $\Phi\in\Aut(S)$ and $T\in\Aut(\B,\mu)$ satisfy
		\eqref{eq:cov}. If there are $I\in\B$, $\mu(I)>0$, and $u\in S$
		such that $T(A)=uA$ for every $A\le I$, then some $v\in S$ agrees
		with $T$ on all of $\B$.
	\end{lemma}
	
	\begin{proof}
		Write $I = [I_n]_n$.	Choose an integer $t$ with $t\mu(I)>1$. On a member of $\cW$,
		$t|I_n|\ge M_n$, so $X_n$ can be partitioned into $t$ sets of
		size at most $|I_n|$. Each is contained in a permutation image of
		$I_n$. Hence there are $s_1,\ldots,s_t\in S$ with
		$\bigvee_{i=1}^t s_iI=1$.
		
		By 	\eqref{eq:cov}, for every $A\in\B$ with $A\leq s_iI$, $T(A)=u_iA$ with  $u_i=\Phi(s_i)u s_i^{-1}\in S.$
		Refine the cover to a partition
		$D_i=s_iI\setminus\bigvee_{j<i}s_jI$. Then $T$ agrees with $u_i$
		on the whole ideal below $D_i$, and the $u_iD_i=T(D_i)$
		also form a partition.
		
		Choose exact coordinate partitions
		$X_n=\bigsqcup_{i=1}^tD_{i,n}$ representing the $D_i$, and
		representatives $u_{i,n}$ of $u_i$. 
		Put $B_{i,n}=u_{i,n}(D_{i,n})$ and
		\[
		\tau_n=\sum_{j<i}|B_{i,n}\cap B_{j,n}|.
		\]
		The sequence $(\bigcup_{j<i} B_{i,n}\cap B_{j,n})_n$ represents zero in $\B$, so $\tau_n/M_n\to_{\cW}0$. Retain $u_{i,n}|_{D_{i,n}}$ only at
		points whose images do not belong to $\bigcup_{j<i}B_{j,n}$.
		The retained ranges are disjoint, and at most $\tau_n$ points
		have been removed from the combined domains. Complete the resulting
		partial bijection to a permutation $v_n$ of $X_n$.
		
		For every $A\le D_i$, choose representatives $A_n\subseteq D_{i,n}$.
		Then
		\[
		d_\triangle(v_nA_n,u_{i,n}A_n)\le2\tau_n/M_n
		\to_{\cW}0.
		\]
		Thus $v=[v_n]$ agrees with $T$ on every ideal below $D_i$. 
		Because the $D_i$ for $i=1\ldots t$ form a partition of $\B$, this proves the assertion.
	\end{proof}
	
	\begin{lemma}\label{lem:faithful}
		The natural action of $S_{\Uf}$ on $\B$ is faithful.
	\end{lemma}
	
	\begin{proof}
		Let $s=[s_p]_{\Uf}\in S_{\Uf}$ and suppose that $s$ acts trivially
		on $\B$. For each $p$, choose a subset $A_p\subseteq K_p$ by taking
		alternating points on every nontrivial cycle of $s_p$, and taking no
		points on the fixed points of $s_p$. Then $|s_p(A_p)\D A_p|\ge\frac12|\supp(s_p)|.$
		Since $s$ acts trivially on $\B$,
		\[
		\lim_{\Uf}\frac{|s_p(A_p)\D A_p|}{|K_p|}=0.
		\]
		Hence
		\[
		\lim_{\Uf}\frac{|\supp(s_p)|}{|K_p|}=0.
		\]
		This means exactly that $d_H(s,1)=0$ in the metric ultraproduct.
		Thus $s=1$.
	\end{proof}
	
	\begin{proof}[Proof of Theorem~\ref{thm:A}]
		Let $\Phi\in\Aut(S)$, and let $T=\widehat\Phi$ be supplied by
		Proposition~\ref{prop:diagonal}. Apply the preceding construction to
		the pair $\alpha=(\Phi,T)$. The codes fixed above have
		uniformly positive rate in the ambient sets $X_n$, by
		Lemma~\ref{lem:definablecodes}. Proposition~\ref{prop:codelift}
		provides a specified coordinate lift of $T$ on these codes.
		Lemma~\ref{lem:information-set} therefore gives an internal
		permutation agreeing with $T$ on a positive-measure ideal.
		Lemma~\ref{lem:local-global} gives $v\in S$ whose action on all
		of $\B$ is $T$.
		
		For $g\in S$ and $A\in\B$, \eqref{eq:cov} now gives
		$\Phi(g)vA=vgA$. %Since $v$ acts bijectively on $\B$,
		%$\Phi(g)$ and $vgv^{-1}$ have the same event action.
		Lemma~\ref{lem:faithful} therefore implies $\Phi(g)=vgv^{-1}$ for every $g\in S$. The enumeration $n\mapsto p_n$ identifies $S$ with the
		group in Theorem~\ref{thm:A}, proving the assertion.
	\end{proof}
	
	As mentioned before, under the Continuum Hypothesis $\CH$, universal
	sofic groups admit outer automorphisms. Complemented by
	Theorem~\ref{thm:A}, this proves the claim that the existence of such
	an ultrafilter is independent of $\ZFC$.
	
	\section{Centralizers and Loeb automorphisms}
	\label{sec:recovered-centralizers1}
	
	\subsection{The regular-action model from \texorpdfstring{$\SL_3(\bbZ)$}{SL3(Z)}}\label{sec:model1}
	In this section we discuss observations that, while interesting in their own right as structure results for automorphisms of $S_\cF$, are motivated by an alternative, presently incomplete, path to proving Theorem~\ref{thm:A}. 
	\begin{notation}
		Fix $\Gamma=\SL_3(\bbZ)$. Let $\cF$ be a non-principal ultrafilter on the set of primes. For every prime $p$, let $q_p:\Gamma\twoheadrightarrow K_p:=\PSL_3(\bbF_p)$ be the reduction map modulo $p$, followed by the quotient by the center. We let $K_p$ act on itself by $\lambda_p(g)(x)=gx$ and $\rho_p(g)(x)=xg^{-1}$. The associated metric ultraproduct is $S_{\cF}:=\prod_{\cF}(\Sym(K_p),\dH)$, and the standard homomorphism $\pi:\Gamma\to S_{\cF}$ is $\pi(\gamma)=[\rho_p(q_p(\gamma))]_{\cF}$.
		Define $L:=\Cen(\pi(\Gamma))$ and $R:=\Cen(L)$, where $C(H)$ denotes the centralizer of a subgroup $H$ in $S_{\cF}$.
		
		Note that $\lambda_p(K_p)$  are $1$-discrete subgroups of $\Sym(K_p)$ and the metric ultraproduct $\prod_{\cF} \lambda_p(K_p) \leq S_{\cF}$ is naturally identified with the algebraic ultraproduct $\prod_{\cF} K_p$. The same happens for the right regular representations $\rho_p(K_p)$.
	\end{notation}  
	
	We will recover the image of $R$ under an arbitrary automorphism of
	$S_\cF$ as an algebraic ultraproduct of regular copies of $K_p$,
	assuming that $\cF$ is rigid for finite fields. Restriction to $R$
	then gives an automorphism of $\prod_\cF K_p$ after these copies
	are identified. If for $\Phi\in\Aut(S_{\cF})$ this automorphism is internal then there exists $u\in S_{\cF}$
	such that $\Ad(u^{-1})\circ\Phi$ restricts to the identity on $R$.
	
	\begin{proposition}
		\label{prop:regular-centralizers1}
		One has $L=\prod_{\cF}\lambda_p(K_p)$ and $R=\prod_{\cF}\rho_p(K_p)$. In particular, both $L$ and $R$ are canonically isomorphic to $\prod_{\cF}K_p$.
	\end{proposition}
	
	\begin{proof}
		By a basic general property of the left and right regular representations of groups, we have for each prime $p$:
		\[
		\Cen_{\Sym(K_p)}(\rho_p(K_p))=\lambda_p(K_p)
		\qquad\text{and}\qquad
		\Cen_{\Sym(K_p)}(\lambda_p(K_p))=\rho_p(K_p).
		\]
		For each prime $p$, the reduction map $\SL_3(\bbZ)\to \SL_3(\bbF_p)$ is surjective, hence so is $q_p:\Gamma\twoheadrightarrow K_p$.
		Conjugation by the inversion permutation $x\mapsto x^{-1}$
		interchanges the left and right regular actions.
		Thus Lemma~\ref{lem:kazhdan-distance}, applied after this
		conjugation, shows that every element centralizing $\pi(\Gamma)$
		has distance 0 from $\prod_{\cF}\lambda_p(K_p)$.
		The reverse inclusion follows from the displayed finite centralizer
		identities, proving the assertion about $L$.
		An element centralizing $L$ in particular centralizes the left
		translations associated to the finite Kazhdan set in that lemma;
		applying the lemma directly puts it in
		$\prod_{\cF}\rho_p(K_p)$. The reverse inclusion is again
		immediate. The regular copies are $1$-discrete, so their metric
		and algebraic ultraproducts agree.
	\end{proof}
	
	\subsection{Functoriality and centralizers}
	
	We now recover the right regular ultraproduct after an automorphism of
	$S_{\cF}$. We use the uniform centralizer estimate of
	Lemma~\ref{lem:kazhdan-distance}, the finite approximations from
	Appendix~\ref{sec:app}, and the flexible stability theorem of
	Becker--Chapman~\cite[Theorem~1.2]{BC}. Finite-field rigidity will
	identify the recovered finite groups with the original $K_p$.
	We also use that every automorphism of $S_{\cF}$ is
	isometric, by~\cite[Theorem~4.1]{Paunescu}.
	
	Fix $\Phi\in\Aut(S_{\cF})$. Define $L_\Phi:=\Cen(\Phi(\pi(\Gamma)))$ and $R_\Phi:=\Cen(L_\Phi)$.
	
	\begin{proposition}
		\label{prop:image-centralizers1}
		One has $\Phi(L)=L_\Phi$ and $\Phi(R)=R_\Phi$.
	\end{proposition}
	
	\begin{proof}
		Because $\Phi$ is an automorphism,
		$\Phi(L)=\Phi(\Cen(\pi(\Gamma)))=\Cen(\Phi(\pi(\Gamma)))=L_\Phi,$
		and similarly $\Phi(R)=\Phi(\Cen(L))=\Cen(\Phi(L))=\Cen(L_\Phi)=R_\Phi.$
	\end{proof}
	
	\begin{proposition}
		\label{prop:recovered-psl31}
		Suppose that $\cF$ is rigid for finite fields.
		Let $\Phi\in\Aut(S_{\cF})$. Then $R_\Phi:=\Phi(R)$
		is represented by an algebraic ultraproduct $R_\Phi=\prod_{\cF}R_{\Phi,p},$ where, for $\cF$-almost all $p$, the group $R_{\Phi,p}\leq \Sym(K_p)$ acts regularly on $K_p$, and $R_{\Phi,p}\cong \PSL_3(E_p)$ for some finite field $E_p$. Moreover,
		$\{p:E_p\cong \bbF_p\}\in\cF.$
		
		Consequently, after modifying the representing sequence on an
		$\cF$-small set, one may choose isomorphisms $\theta_p^0:K_p\to R_{\Phi,p}$ for all $p$.
	\end{proposition}
	
	\begin{proof}
		By Proposition~\ref{prop:regular-centralizers1}, $R=\prod_{\cF}\rho_p(K_p)$ is a $1$-discrete algebraic ultraproduct. Lemmas~\ref{lem:kazhdan-distance} and~\ref{lem:errorbound}
		express the distance to $R$ by a fixed continuous formula with
		parameters given by the left translations associated to a finite
		generating Kazhdan set of $\Gamma$. Transporting these parameters
		by the isometric automorphism $\Phi$ gives a formula for the
		distance to $R_\Phi=\Phi(R)$, which is again $1$-discrete.
		
		Apply Lemmas~\ref{lem:discrete} and~\ref{lem:discrete-operations}
		to $R_\Phi$ and to multiplication, inversion and the identity.
		They give finite $1/2$-separated sets
		$D_p\subseteq\Sym(K_p)$ with operations obtained by rounding the
		ambient group operations to nearest points of $D_p$.
		Their algebraic ultraproduct, with these operations, is isomorphic
		to $R_\Phi$. By \los's theorem these structures are groups for
		$\cF$-almost all $p$; denote them by $H_p$.
		The inclusions $f_p:H_p\to\Sym(K_p)$ have uniform multiplicative
		defect tending to zero:
		\[
		\varepsilon_p:=\max_{a,b\in H_p}
		d_H(f_p(ab),f_p(a)f_p(b))\to_{\cF}0.
		\]
		Moreover, $\prod_{\cF}H_p\cong R_\Phi\cong\prod_{\cF}K_p$. Theorem~\ref{thm:recognition} therefore gives $H_p\cong\PSL_3(E_p)$ for finite fields $E_p$ on a member of $\cF$. Since $\cF$ is rigid for finite fields, Proposition~\ref{prop:internal} gives
		$\{p:E_p\cong\bbF_p\}\in\cF$.
		
		Applying the flexible stability theorem of Becker--Chapman
		\cite[Theorem~1.2]{BC} to each finite group $H_p$, we obtain
		homomorphisms $h_p:H_p\to\Sym(Y_p)$, where $K_p\subseteq Y_p$,
		$|Y_p|/|K_p|\to_{\cF}1$, and $h_p$ is uniformly $o_{\cF}(1)$-close to $f_p$ in the extended Hamming distance (which also counts the added points as disagreements).
		The $1/2$-separation of $f_p(H_p)$ implies that $h_p$ is injective
		for $\cF$-almost all $p$. Put $R_{\Phi,p}:=h_p(H_p)\leq\Sym(Y_p)$.
		These groups represent $R_\Phi$ under the natural identification
		of the metric ultraproducts on $Y_p$ and on $K_p$.
		
		We claim that the $R_{\Phi,p}$-action has an orbit $O_p$ with
		$|O_p|/|Y_p|\to_{\cF}1$.
		The action of $\pi(\Gamma)$ on the Loeb measure algebra is ergodic.
		Indeed, if $Q$ is a finite Kazhdan set with constant $\kappa>0$,
		the Kazhdan inequality applied to centered indicator functions in
		the transitive finite actions gives
		\[
		\kappa^2\mu(A)(1-\mu(A))\leq\max_{q\in Q}\mu(\pi(q)A\D A)
		\qquad(A\in\B).
		\]
		Thus an invariant event has measure $0$ or $1$.
		Proposition~\ref{prop:diagonal} transports this ergodicity to
		$\Phi(\pi(\Gamma))$. If the claim failed, on a member of
		$\cF$ one could choose unions $A_p$ of $R_{\Phi,p}$-orbits
		whose relative sizes are bounded away from both $0$ and $1$.
		Their Loeb class would be invariant under $R_\Phi$, hence under
		$\Phi(\pi(\Gamma))\subseteq R_\Phi$, a contradiction.
		
		Thus $|R_{\Phi,p}|=|\PSL_3(\bbF_p)|=|K_p|.$
		Since $O_p$ is an $R_{\Phi,p}$-orbit, we have $
		|O_p|\leq |R_{\Phi,p}|=|K_p|.$ On the other hand, $|O_p|/|K_p|\to_{\cF}1.$ Therefore, for $y_p\in O_p$,
		\[
		|\operatorname{Stab}_{R_{\Phi,p}}(y_p)|
		=\frac{|R_{\Phi,p}|}{|O_p|}\to_{\cF}1.
		\]
		The stabilizer size is an integer, hence it equals $1$ for
		$\cF$-almost all $p$. Thus $O_p$ is a regular $R_{\Phi,p}$-orbit on an $\cF$-large set.
		
		Replacing $Y_p$ by the conull regular orbit $O_p$ does not change the metric ultraproduct. Since $|O_p|=|K_p|$ for $\cF$-almost all $p$, choose bijections $j_p:K_p\to O_p$ fixing $K_p\cap O_p$.
		Because $|Y_p\setminus K_p|=o_{\cF}(|K_p|)$, transporting
		the restricted actions along $j_p$ changes representatives on only
		$o_{\cF}(|K_p|)$ points, uniformly over $R_{\Phi,p}$.
		Thus this identification preserves the embedded ultraproduct
		subgroup $R_\Phi$. Consequently, $R_\Phi$ is represented by genuine regular subgroups $R_{\Phi,p}\leq \Sym(K_p),$ as required.
		
		Hence, after modifying the representing sequence on an $\cF$-small set, we may choose isomorphisms $\theta_p^0:K_p\to R_{\Phi,p}.$
	\end{proof}
	
	%\subsection{Right-sided normalization}
	
	We write $R_p=\rho_p(K_p)\leq \Sym(K_p)$, so that $R=\prod_{\cF}R_p$.
	
	\begin{proposition}
		\label{prop:right-normalization1}
		If $\cF$ is rigid for finite fields, then for every $\Phi\in\Aut(S_{\cF})$ there exists $u\in S_{\cF}$ such that $\Psi:=\Ad(u^{-1})\circ\Phi$ satisfies $\Psi|_R=\id_R$.
	\end{proposition}
	
	\begin{proof}
		Choose an isomorphism $\iota \colon R\to \prod_{\cF}K_p$ coming from the right regular identification $R=\prod_{\cF}\rho_p(K_p).$
		By Proposition~\ref{prop:recovered-psl31}, choose coordinatewise
		isomorphisms $\theta_p^0:K_p\to R_{\Phi,p}$ and let $\iota_\Phi:
		\prod_{\cF}R_{\Phi,p}\to\prod_{\cF}K_p$ be the inverse of the induced coordinatewise isomorphism. Then $\alpha:=\iota_\Phi\circ \Phi|_R\circ \iota^{-1}$ is an automorphism of $\prod_{\cF}K_p.$
		By Proposition~\ref{prop:internal}, $\alpha$ is internal. Hence
		$\Phi|_R$ is represented, modulo $\cF$, by coordinatewise
		isomorphisms $\theta_p:R_p\to R_{\Phi,p}.$
		
		Fix basepoints $x_p,y_p\in K_p$. Since $R_p$ and $R_{\Phi,p}$ both act
		regularly on $K_p$, letting
		\[
		u_p(r x_p)=\theta_p(r)y_p\qquad (r\in R_p)
		\]
		defines a bijection $u_p:K_p\to K_p$, and
		\[
		u_p r u_p^{-1}=\theta_p(r)\qquad(r\in R_p).
		\]
		Putting $u=[u_p]_{\cF}\in S_{\cF},$ we get $ \Ad(u^{-1})\circ\Phi|_R=\mathrm{id}_R.$
	\end{proof}
	\subsection{Loeb-automorphisms centralizing the right regular action}
	
	Consider the following elementary consequence of Proposition~\ref{prop:diagonal}.
	
	\begin{proposition}
		\label{prop:right-centralizing-induced-map1}
		Let $\Theta\in\Aut(S_{\cF})$ satisfy $\Theta|_R=\id_R.$ Then the induced automorphism $\widehat\Theta\in\Aut(\B,\mu)$ centralizes the right regular action of $R$ on $\B$.
	\end{proposition}
	
	\begin{proof}
		Let $r\in R$ and $A\in \B$. By Proposition~\ref{prop:diagonal},
		$\widehat\Theta(r\cdot A)=\Theta(r)\cdot\widehat\Theta(A).$
		Since $\Theta(r)=r$, this gives $\widehat\Theta(r\cdot A)=
		r\cdot\widehat\Theta(A).$
		Thus $\widehat\Theta$ centralizes the action of $R$ on $\B$.
	\end{proof}
	
	This motivates the following question.
	\begin{question} \label{qu1}
		Is every automorphism of the Loeb measure algebra $\B$ that centralizes the right regular action of $R$ induced by left translation by an element of $L$?
	\end{question}
	
	We don't know whether the answer is yes, provably in $\ZFC$, or whether this answer is even consistent. However, a positive answer would imply that every automorphism of
	$S_{\cF}$ fixing $R$ pointwise is inner, by
	Proposition~\ref{prop:right-centralizing-induced-map1} and
	Lemma~\ref{lem:faithful}. Combining this with
	Proposition~\ref{prop:right-normalization1} gives the following consequence.
	In particular, in any model where Question~\ref{qu1} has a positive answer for some ultrafilter $\cF$ that is rigid for finite fields, $S_\cF$ would have trivial outer automorphism group for this ultrafilter.
	
	The following lemma points out a sufficient condition for a positive answer to Question~\ref{qu1} in the specific case in which the Loeb measure-algebra automorphism admits a sufficiently nice point-map realization.  The existence of any point map realization at all is not automatic for arbitrary complete probability algebras. It however does follow from  compactness of the associated hyperfinite Loeb space, in Fremlin's sense (\cite[342A]{Fremlin}). 
	Since a compact finite measure space is locally
	compact \cite[342H(a)]{Fremlin}, Fremlin's representation theorem
	\cite[343B(v)]{Fremlin} applies in this case and gives a measurable point representative for every order-continuous measure-preserving Boolean automorphism of the Loeb measure algebra. Compactness of hyperfinite Loeb spaces holds in certain models where also finite-field-rigid ultrafilters exist by a result of Jin--Shelah \cite[Corollary~5]{JinShelah}.  In particular, let $M=N[G]$ be obtained by adding $\lambda$ Cohen reals to a model $N\models\ZFC$, where $\lambda>(2^\omega)^N$ and $N\models \lambda^\omega=\lambda.$
	In this extension $2^\omega=\lambda$ and every hyperfinite Loeb space associated to an ultrafilter on a countable set is compact.
	Even when point representatives exist, commutation on the measure
	algebra does not by itself give almost-everywhere pointwise
	commutation for a chosen representative: the Loeb space need not
	be countably separated, as required for the uniqueness assertion
	in~\cite[343F]{Fremlin}. 
	
	We do not know whether one can choose a
	representative that is almost-everywhere equivariant for each fixed
	right translation and for which the set $E$ in the following lemma
	is Loeb-product measurable.
	The product $\boxtimes$ used here is the Loeb product.  For a hyperfinite group considered as a Loeb space, the group multiplication is in general not
	measurable as a map from the ordinary product of the Loeb space with itself
	to the Loeb space.  However, in the hyperfinite case, the multiplication is
	measurable with respect to the Loeb product of the two hyperfinite Loeb
	spaces. Indeed, the finite multiplication maps send uniform product
	measure to uniform counting measure, so internal approximation gives measurability also for the completed Loeb measures.
	For the Loeb product construction see Keisler--Sun \cite[Theorem~5.2 and Corollary~6.2]{KeislerSun}; its Fubini property follows from finite Fubini and Loeb approximation.
	
	\begin{lemma}
		Let $K:=\prod_{\cF}K_p$ and let $X=K$ be the hyperfinite counting Loeb probability space and let $\B$ be its completed Loeb measure algebra. Let $T\in\Aut(\B,\mu)$; a measure-preserving map $t:X\to X$ represents $T$ if $[t^{-1}(A)]=T^{-1}([A])$ for every Loeb measurable set $A$. If $T$ commutes with the right translations $\rho_b(x)=xb^{-1}$, $b\in K$, the following are equivalent.
		
		\begin{enumerate}
			\item\label{it:1} there exists a measure-preserving Loeb measurable map $t:X\to X$ representing $T$ such that, for every fixed $b\in K$,
			$t(xb^{-1})=t(x)b^{-1}$ for almost every $x\in X$, and such that the following set is Loeb-product measurable 
			\[E=\{(x,b):t(xb^{-1})=t(x)b^{-1}\}\subseteq X\boxtimes X.\]
			\item\label{it:2} $T$ is induced by
			left translation by a unique element of $K$.
		\end{enumerate}
		Consequently, $C_{\Aut(\B,\mu)}(R)=L$ if and only if
		every $T$ in this centralizer has a representative as in~(\ref{it:1}).
	\end{lemma}
	\begin{proof}
		For the only non-trivial direction, assume there exists a
		measure-preserving Loeb measurable map $t:X\to X$ representing $T$ and satisfying~(\ref{it:1}), and form the Loeb-product measurable set
		\[E=\{(x,b):t(xb^{-1})=t(x)b^{-1}\}\subseteq X\boxtimes X.\]
		For every fixed $b\in K$, the pointwise equivariance assumption says that $E_b=\{x:(x,b)\in E\}$
		is conull in $X$.  By Fubini for the Loeb product, $E$ has Loeb product measure one.  Hence there exists $x_0\in X$ such that
		$E^{x_0}=\{b:(x_0,b)\in E\}$ is conull in $K$.
		
		Set $z=t(x_0)x_0^{-1}\in K.$ If $b\in E^{x_0}$ and $y=x_0b^{-1}$, then
		\[t(y)=t(x_0b^{-1})=t(x_0)b^{-1}=zx_0b^{-1}=zy.\]
		As $b$ ranges over the conull set $E^{x_0}$, the elements
		$y=x_0b^{-1}$ range over a conull subset of $X$.  Thus $t(y)=zy$ for almost every $y$, so $T$ is left translation by $z$.
		Conversely, if $T$ is induced by left translation by $z$, choose
		$t(y)=zy$. This is an internal measure-preserving permutation,
		and $E=X\boxtimes X$, so~(\ref{it:1}) holds. The element $z$ is unique
		by the faithfulness of the Loeb action (Lemma~\ref{lem:faithful}).
		The final assertion follows by applying the equivalence to every
		member of the centralizer, since left translations commute with
		right translations.
	\end{proof}
	
	\begin{proposition}
		If $\cF$ is rigid for finite fields, let $\Phi\in\Aut(S_\cF)$ and choose $u\in S_\cF$ as in
		Proposition~\ref{prop:right-normalization1}, so that
		$\Psi:=\Ad(u^{-1})\circ\Phi$ fixes $R$ pointwise. Then $\Phi$
		is inner if and only if $\widehat\Psi$ satisfies the equivalent
		conditions~(\ref{it:1})--(\ref{it:2}) of the preceding lemma. This criterion is
		independent of the choice of $u$.
	\end{proposition}
	
	\begin{proof}
		Let $\Phi\in\Aut(S_{\cF}).$ By Proposition~\ref{prop:right-normalization1}, there exists $u\in S_{\cF}$ such that
		$\Psi:=\Ad(u^{-1})\circ\Phi$ satisfies $\Psi|_R=\id_R.$
		If $\Phi=\Ad(v)$ is inner, then $\Psi=\Ad(u^{-1}v)$ and $u^{-1}v\in C(R)=L$. Its left-translation action on $\B$ is $\widehat\Psi$ by
		Proposition~\ref{prop:diagonal}, so condition~(\ref{it:2}) holds.
		Conversely, suppose that $\widehat\Psi$ satisfies the criterion.
		Let $\widehat\Psi\in\Aut(\B,\mu)$ be the measure-preserving automorphism from Proposition~\ref{prop:diagonal}. By Proposition~\ref{prop:right-centralizing-induced-map1},
		$\widehat\Psi$ centralizes the action of $R$ on $\B$. The preceding lemma therefore gives an element $\ell\in L$ whose action on $\B$ is exactly $\widehat\Psi$.
		
		Put $\Theta:=\Ad(\ell^{-1})\circ\Psi.$
		Since $\ell\in L=C(R)$, the automorphism $\Theta$ still fixes $R$
		pointwise. Moreover the induced automorphism of $\B$ is trivial:
		$\widehat\Theta=\ell^{-1}\circ\widehat\Psi=\mathrm{id}_\B.$
		For every $s\in S_{\cF}$ and every $A\in \B$, the intertwining
		relation from Proposition~\ref{prop:diagonal} gives
		\[
		\Theta(s)\cdot A=\widehat\Theta(s\cdot\widehat\Theta^{-1}(A))=s\cdot A.
		\]
		By Lemma~\ref{lem:faithful}, $\Theta(s)=s$ for all
		$s\in S_{\cF}$. Hence $\Theta=\id_{S_{\cF}}.$  Since the argument applies to every such $u$, the criterion is independent of its choice.
	\end{proof}
	
	\section{Applications to reduced metric products}\label{sec:applications}
	
	In this section we record a consequence of the preceding construction for
	automorphism groups of metric reduced products.
	
	\medskip
	
	Let
	\[
	\Sigma:=\left\{\cU\in\bbN^*:\prod_{\cU}(\Sym(n),\dH)
	\text{ has trivial outer automorphism group}\right\}.
	\]
	
	We now show that the set $\Sigma$ is dense in $\bbN^*$. 
	
	\begin{lemma}
		\label{lem:ben-reindexing}
		Let $(m_i)_i$ be a strictly increasing sequence of natural numbers such that $m_i\to\infty$ and $\frac{m_{i+1}}{m_i}\to 1.$
		Let $\cF$ be a non-principal ultrafilter on $\bbN$.  For every
		infinite set $A\subseteq\bbN$ there are a strictly increasing map
		$g:\bbN\to\bbN$ and a non-principal ultrafilter
		$\cV$ on $\bbN$ with $A\in\cV$ such that
		\[\prod_{\cF}(\Sym(m_{g(i)}),\dH)\cong\prod_{\cV}(\Sym(n),\dH).\]
	\end{lemma}
	
	\begin{proof}
		Write $A=\{a_1<a_2<\cdots\}$.  For each sufficiently large $j$, choose
		$r(j)$ such that $m_{r(j)}\leq a_j<m_{r(j)+1}.$
		Then $r(j)\to\infty$ and
		\[
		1\leq \frac{a_j}{m_{r(j)}}<\frac{m_{r(j)+1}}{m_{r(j)}}\to 1.
		\]
		Passing to a subsequence, choose indices $j_1<j_2<\cdots$ such that
		$g(i):=r(j_i)$ is strictly increasing.  Put $h(i):=a_{j_i}.$
		Then $h(i)\in A$ and $ h(i)/m_{g(i)}\to 1. $
		
		Define $\cV:=h_*\cF.$  Since $h(\bbN)\subseteq A$, we have $A\in\cV$. Since $h$ is strictly increasing, $\cV$ is non-principal.  By the definition of
		push-forward,
		\[
		\prod_{\cV}(\Sym(n),\dH)\cong\prod_{\cF}(\Sym(h(i)),\dH).
		\]
		Finally, the asymptotic equivalence $h(i)/m_{g(i)}\to 1$ and the cut-and-lift estimates for finite symmetric groups \cite[Lemma~2.4]{DBT} give
		\[
		\prod_{\cF}(\Sym(h(i)),\dH)\cong\prod_{\cF}(\Sym(m_{g(i)}),\dH).
		\]
		This proves the claim.
	\end{proof}
	
	\begin{proposition}
		\label{prop:dense-hamming-rigid}
		Assuming there exists a non-principal ultrafilter $\cF$ on $\bbN$ which is rigid for $t^{\mathrm{ind}}_1$-incidence structures, the set $\Sigma$ is dense in $\bbN^*$.
	\end{proposition}
	
	\begin{proof}
		If $p$ is a prime, then $|\PSL_3(\bbF_p)| = p^3(p^3-1)(p^2-1)$ if $p$ is congruent to $2$ modulo $3$. Let $p_i$ be the $i$-th prime number congruent to $2$ modulo $3$. Then, by the prime number theorem for arithmetic progressions, we have $p_i / (2 i \log i) \to 1$ as $i \to \infty$. Therefore, $m_i = |\PSL_3(\bbF_{p_i})|$ will satisfy $m_{i+1}/m_i \to 1$ as $i \to \infty$.
		
		Let $A\subseteq\bbN$ be infinite.  By Lemma~\ref{lem:ben-reindexing},
		there are a strictly increasing map $g:\bbN\to\bbN$ and a
		non-principal ultrafilter $\cV$ with $A\in\cV$ such that
		\[
		\prod_{\cV}(\Sym(n),\dH)\cong\prod_{\cF}(\Sym(m_{g(i)}),\dH).
		\]
		The right-hand side is
		\[
		\prod_{\cF}\bigl(\Sym(\PSL_3(\bbF_{p_{g(i)}})),\dH\bigr).
		\]
		The proof of Theorem~\ref{thm:A} applies to the sequence of finite
		fields $(\bbF_{p_{g(i)}})_i$ with the same ultrafilter $\cF$.  
		Hence this metric ultraproduct has trivial outer automorphism group.  Therefore $\cV\in\Sigma$ and $A\in\cV$.
		
		Since every non-empty basic clopen subset of $\bbN^*$ is of the form
		$A^*=\{\cU\in\bbN^*:A\in\cU\}$ for some infinite $A\subseteq\bbN$, this proves that $\Sigma$ is dense.
	\end{proof}
	
	We next pass from metric ultraproducts to metric reduced products.  Let
	$(k_n)_n$ be a sequence of natural numbers with $k_n\to\infty$ and put
	\[\Sym[(k_n)_n]=\prod_n\Sym(k_n)\big/\{(a_n)_n:\dH(a_n,1)\to 0\}.\]
	For $\cU\in\bbN^*$, write $\Sym[(k_n)_n]_{\cU}:=\prod_{\cU}(\Sym(k_n),\dH)$ for the corresponding metric ultraproduct fibre.
	
	\begin{lemma}
		\label{lem:dense-good-fibres-general-sequence}
		If there exists a non-principal ultrafilter $\cF$ on $\bbN$ which is rigid for $t^{\mathrm{ind}}_1$-incidence structures, then for every sequence $(k_n)_n$ with $k_n\to\infty$, the set
		\[\Sigma_{(k_n)}:=\left\{\cU\in\bbN^*:\Sym[(k_n)_n]_{\cU}
		\text{ has trivial outer automorphism group}\right\}\]
		is dense in $\bbN^*$.
	\end{lemma}
	
	\begin{proof}
		Let $A\subseteq\bbN$ be infinite.  Since $k_n\to\infty$, there is an
		infinite subset $B\subseteq A$ such that the values $k_n$, $n\in B$, are pairwise distinct.  Put $C:=\{k_n:n\in B\}.$ Then $C$ is an infinite subset of $\bbN$.  By Proposition~\ref{prop:dense-hamming-rigid}, choose $\cV\in\Sigma$ such that $C\in\cV.$
		
		Let $h_0:C\to B$ be the inverse of the bijection $B\to C, n\mapsto k_n.$
		Extend $h_0$ arbitrarily to a map $h:\bbN\to\bbN.$
		Define $\cU:=h_*\cV.$ Since $C\in\cV$ and $h(C)=B\subseteq A$, we have $A\in\cU.$
		Moreover, $\cU$ is non-principal: if $F\subseteq\bbN$ is finite,
		then $h^{-1}(F)\cap C$ is finite, because $h|_C=h_0$ is injective, and hence
		$h^{-1}(F)\notin\cV$.
		
		Let $\kappa:\bbN\to\bbN$, $\kappa(n)=k_n.$
		On the $\cV$-large set $C$ we have $\kappa(h(m))=m.$
		Therefore $\kappa_*\cU=\kappa_*h_*\cV=(\kappa\circ h)_*\cV
		=\cV.$
		Consequently,
		\[
		\prod_{\cU}(\Sym(k_n),\dH)\cong\prod_{\cV}(\Sym(k_{h(m)}),\dH)
		\cong\prod_{\cV}(\Sym(m),\dH),
		\]
		where the last isomorphism uses $k_{h(m)}=m$ on the $\cV$-large set $C$.
		
		Since $\cV\in\Sigma$, the ultraproduct $\prod_{\cV}(\Sym(m),\dH)$
		has trivial outer automorphism group.  Hence $\cU\in\Sigma_{(k_n)}.$
		Since also $A\in\cU$, every non-empty basic clopen subset of
		$\bbN^*$ meets $\Sigma_{(k_n)}$.  Thus $\Sigma_{(k_n)}$ is dense.
	\end{proof}
	
	The following lemma produces a tuple $
	\bar r_n=(r_{1,n},\ldots,r_{q,n})\in\Sym(k_n)^q
	$ with a particular approximate centralizer property needed for the application to reduced metric products.  The construction is a variant of the left-right regular generators used earlier.
	
	\begin{lemma}
		\label{lem:uniform-marker-tuple}
		Let $(k_n)_n$ be any sequence with $k_n\to\infty$.  There are an integer
		$q\geq 1$ and tuples
		$
		\bar r_n=(r_{1,n},\ldots,r_{q,n})\in\Sym(k_n)^q
		$
		with the following property.  For every $\varepsilon>0$ there are
		$\delta>0$ and $N\in\bbN$ such that, for all $n\geq N$ and all
		$v\in\Sym(k_n)$,
		\[
		\max_{1\leq j\leq q}
		\dH(vr_{j,n},r_{j,n}v)<\delta
		\quad\Rightarrow\quad
		\dH(v,1)<\varepsilon.
		\]
	\end{lemma}
	
	\begin{proof}
		Choose a sequence of primes $(p_i)_i$ such that
		\[m_i:=|\PSL_3(\bbF_{p_i})|\quad\text{satisfies}\quad
		\frac{m_{i+1}}{m_i}\to 1.\]
		For each $n$, choose $i(n)$ maximal with $m_{i(n)}\leq k_n$ and put
		$H_n:=\PSL_3(\bbF_{p_{i(n)}}),$ $m_n:=|H_n|.$
		Then $m_n/k_n\to 1$.
		
		Fix a finite symmetric generating set $E$ of $\SL_3(\bbZ)$.  Its images in the quotients $H_n$ give uniformly expanding Cayley graphs by property (T), equivalently by the standard expander theorem for congruence quotients of $\SL_3(\bbZ)$.  Let $E_n=\{a_{1,n},\ldots,a_{d,n}\}\subseteq H_n$ be the image of $E$.  Let $\lambda_n$ and $\rho_n$ denote the left and right regular actions of $H_n$ on itself: $\lambda_n(g)(x)=gx,$ and $\rho_n(g)(x)=xg^{-1}.$
		View $H_n$ as a subset of $\{1,\ldots,k_n\}$ of cardinality $m_n$, and
		extend the permutations $\lambda_n(a_{j,n}),$ and $\rho_n(a_{j,n})
		$by the identity on the complement.  Let $\bar r_n$ be the resulting tuple, as $j$ ranges from $1$ to $d$, containing both the left and the right generators.
		
		We claim that this tuple has the required property.  Indeed, the uniform centralizer estimates for expander actions from \cites{Kun,KT}, in the form used in \cite[Corollary~3.4]{AT}, imply that a permutation of $H_n$ which almost commutes with the left regular generators is close, in normalized Hamming distance on $H_n$, to a right translation.  If it also almost commutes with the right regular generators, then this right translation almost centralizes the right regular action of the generating set.  Since the right regular action is $1$-discrete and $H_n$ is centreless, this forces the right translation to be the identity, provided the error is sufficiently small.
		Thus the approximate centralizer of the left-right tuple on $H_n$ is uniformly trivial.
		
		Finally, the complement of $H_n$ in $\{1,\ldots,k_n\}$ has relative size
		\[1-\frac{m_n}{k_n}\to 0.\]
		Extending the tuple by the identity on this complement therefore changes the normalized Hamming estimates only by an $o(1)$ error.  Hence the same uniform approximate-centralizer conclusion holds inside $\Sym(k_n)$.
	\end{proof}
	
	By \cite[Theorem~3.5]{DBT}, every automorphism $\Phi\in\Aut(\Sym[(k_n)_n])
	$ induces a canonical autohomeomorphism $\theta_\Phi\in\operatorname{Homeo}(\bbN^*),$ and, for every $\cU\in\bbN^*$, an isomorphism between the corresponding metric ultraproduct fibres.  In particular, if $\theta_\Phi=\id_{\bbN^*}$, then $\Phi$ induces an automorphism of each fibre $\Phi_{\cU}:\Sym[(k_n)_n]_{\cU}\to\Sym[(k_n)_n]_{\cU}.$
	
	\begin{proposition}
		\label{prop:base-fixing-inner}
		Assume there exists a non-principal ultrafilter $\cF$ on $\bbN$ which is rigid for $t^{\mathrm{ind}}_1$-incidence structures. Let $(k_n)_n$ be a sequence with $k_n\to\infty$.  
		If $\Phi\in\Aut(\Sym[(k_n)_n])$ satisfies $\theta_\Phi=\id_{\bbN^*},$ then $\Phi$ is inner.
	\end{proposition}
	
	\begin{proof}
		Let $\bar r_n=(r_{1,n},\ldots,r_{q,n})$ be the tuple from Lemma~\ref{lem:uniform-marker-tuple}, and put $
		\bar r=[(\bar r_n)]\in \Sym[(k_n)_n]^q.$ Choose a representative
		\[
		\Phi(\bar r)=[(\bar t_n)],\qquad
		\bar t_n=(t_{1,n},\ldots,t_{q,n})\in\Sym(k_n)^q.
		\]
		Define
		\[
		\alpha_n:=\inf_{u\in\Sym(k_n)}\max_{1\leq j\leq q}
		\dH(ur_{j,n}u^{-1},t_{j,n}).
		\]
		The sequence $(\alpha_n)_n$ is bounded.  Hence it defines a continuous
		function on $\bbN^*$ by $\cU\mapsto \lim_{\cU}\alpha_n.$
		
		For every $\cU\in\Sigma_{(k_n)}$ the induced fibre automorphism $\Phi_{\cU}$ is inner, because $\theta_\Phi=\id_{\bbN^*}$ and the fibre over $\cU$ has trivial outer automorphism group.  Therefore $ \lim_{\cU}\alpha_n=0$ for all $\cU\in\Sigma_{(k_n)}.
		$By Lemma~\ref{lem:dense-good-fibres-general-sequence},
		$\Sigma_{(k_n)}$ is dense in $\bbN^*$.  Since the function
		$\cU\mapsto \lim_{\cU}\alpha_n$ is continuous and non-negative, it vanishes on all of $\bbN^*$.  Hence $\alpha_n\to 0.$
		Choose $u_n\in\Sym(k_n)$ such that
		\[
		\max_{1\leq j\leq q}\dH(u_nr_{j,n}u_n^{-1},t_{j,n})\to 0,
		\]
		and put $u=[(u_n)]\in\Sym[(k_n)_n].$ Then $u\bar r u^{-1}=\Phi(\bar r).$
		
		We prove that $\Phi=\Ad(u)$.  Let $x=[(x_n)]\in\Sym[(k_n)_n]$
		and choose a representative $\Phi(x)=[(y_n)].$
		Define
		\[
		\beta_n:=\inf_{w\in\Sym(k_n)}\max\left\{\max_{1\leq j\leq q}
		\dH(wr_{j,n}w^{-1},t_{j,n}),\dH(wx_nw^{-1},y_n)\right\}.
		\]
		Again $(\beta_n)_n$ is a bounded scalar sequence and therefore defines a continuous function on $\bbN^*$.  For every
		$\cU\in\Sigma_{(k_n)}$ the fibre automorphism $\Phi_{\cU}$ is inner so given by conjugation by some element of $\Sym[(k_n)_n]_{\cU}$.  Conjugating by this one element therefore sends $\bar r_{\cU}$ to $\Phi(\bar r)_{\cU}$ and $x_{\cU}$ to $\Phi(x)_{\cU}$. Thus $\lim_{\cU}\beta_n=0$ for all  $\cU\in\Sigma_{(k_n)}.$ Density and continuity give $\beta_n\to 0.$
		Choose $w_n\in\Sym(k_n)$ such that
		\[\max\left\{\max_{1\leq j\leq q}\dH(w_nr_{j,n}w_n^{-1},t_{j,n}),
		\dH(w_nx_nw_n^{-1},y_n)\right\}\to 0.\]
		Both $u_n$ and $w_n$ asymptotically send the marker tuple $\bar r_n$ to $\bar t_n$.  Therefore $w_n^{-1}u_n$ asymptotically centralizes
		$\bar r_n$.  By Lemma~\ref{lem:uniform-marker-tuple}, $\dH(w_n^{-1}u_n,1)\to 0.$ Consequently, $\dH(u_nx_nu_n^{-1},w_nx_nw_n^{-1})\to 0.$
		Since $w_nx_nw_n^{-1}$ represents $\Phi(x)$, it follows that
		$uxu^{-1}=\Phi(x).$ As $x$ was arbitrary, $\Phi=\Ad(u)$.
	\end{proof}
	
	Let $\Theta_{(k_n)}:\Aut(\Sym[(k_n)_n])\to\operatorname{Homeo}(\bbN^*)$
	be the homomorphism given by mapping an automorphism of $\Sym[(k_n)_n]$ to its induced homeomorphis of $\bbN^*$, as defined in \cite[Theorem~3.5]{DBT}, and put
	\[G_{(k_n)}:=\Theta_{(k_n)}(\Aut(\Sym[(k_n)_n])).\]
	
	\begin{proof}[Proof of Theorem~\ref{thm:B}]
		By definition, $\Theta_{(k_n)}$ has image $G_{(k_n)}$, so the only point is to identify its kernel.  Every inner automorphism acts trivially on $\bbN^*$, hence using centerlessness of the groups $\Sym(k_n)$ and their metric ultraproducts we have
		$\Sym[(k_n)_n]=\Inn(\Sym[(k_n)_n])\subseteq \ker\Theta_{(k_n)}.$
		Conversely, if $\Phi\in\ker\Theta_{(k_n)},$ then
		$\theta_\Phi=\id_{\bbN^*}.$
		By Proposition~\ref{prop:base-fixing-inner}, $\Phi$ is inner.  Thus, we obtain $\ker\Theta_{(k_n)}=\Inn(\Sym[(k_n)_n]),$
		and the asserted short exact sequence follows.
	\end{proof}
	
	\section*{Acknowledgements}
	Ben De Bondt is funded by the Deutsche Forschungsgemeinschaft (DFG, German Research Foundation) under Germany's Excellence Strategy EXC 2044/2\,-\,390685587, Mathematics Münster: Dynamics--Geometry--Structure. 
	Andreas Thom acknowledges funding by the Deutsche Forschungsgemeinschaft (SPP 2026 ``Geometry at infinity'').
	ChatGPT 6 was used to assist with drafting, editing, checking parts of this manuscript, as well as an interactive proof assistant. All mathematical content was reviewed, checked, and substantially revised by the authors, who are responsible for the final text.
	The main AI-contribution to the proof is to bring to the attention of the authors the particular family of locally testable binary linear codes from \cite{DELLM}, which the authors found out about using GPT-Astra 6.2 to search for a suitable encoding technique to overcome a gap that had emerged in an earlier proof attempt.

	\appendix
	
	\section{Ultraproduct presentations of separated definable sets}
	\label{sec:app}
	We will use the following elementary observation for turning a bound on the distance to a closed set into a formula for that distance.
	\begin{lemma}
		\label{lem:errorbound}
		Let $Z$ be a metric space with $\text{diam}(z)\leq 1$, let
		$D\subseteq Z$ be nonempty, and let $f:Z\to \bbR_{\geq0}$.
		Suppose that, 
		\[
		f|_D=0,\qquad \dist(z,D)\le f(z)
		\quad(z\in Z).
		\]
		Then
		\begin{equation*}
			\dist(x,D)=\inf_{z\in Z}\min\{1,d(x,z)+f(z)\}.
		\end{equation*}
		Consequently, a fixed formula for $f$ gives a fixed formula for the distance to $D$.
	\end{lemma}
	
	\begin{proof}
		The triangle inequality gives
		$\dist(x,D)\le d(x,z)+f(z)$ for every $z$.
		Since distances are at most $1$, truncation at $1$ preserves this
		inequality. Conversely, take $z\in D$ arbitrarily close to realizing
		$\dist(x,D)$.
	\end{proof}

	The following lemma supplies  for a separated
	definable set a sequence of finite sets that allows to write it as an algebraic ultraproduct. 
	
	\begin{lemma}\label{lem:discrete}
		In a larger ambient metric ultraproduct structure, let $Z=\metprod Z_n$ be a sort of a metric ultraproduct, where the
		$Z_n$ are nonempty finite spaces of diameter at most $1$. Suppose that
		$D\subseteq Z$ is nonempty and $\eta$-separated, where
		$0<\eta\le1$, and that $\dist(x,D)=\varphi(x;\bar a)$
		for a continuous formula $\varphi$ and a finite parameter tuple
		$\bar a=[\bar a_n]_n$. Write $p_n(x)=\varphi_n(x;\bar a_n)$ for its
		coordinate interpretations. There are nonempty $\eta/2$-separated finite sets $D_n\subseteq Z_n$, such that
		\begin{equation}\label{eq:finite-distance-approximation}
			\lim_{n\to\cW}\sup_{x\in Z_n}
			|d_n(x,D_n)-p_n(x)|=0.
		\end{equation}
		The map $\algprod D_n\to D$, sending an element of $\algprod D_n$ represented by a sequence in $\prod_n D_n$ to the element of $\metprod Z_n$ that is represented by the same sequence, is a bijection.
	\end{lemma}
	
	\begin{proof}
		Put
		\[
		q_n(x)=\min_{y\in Z_n}\min\{1,p_n(y)+d_n(x,y)\}.
		\]
		These are $1$-Lipschitz predicates given by a fixed formula. Since
		$p=\dist(\cdot,D)$ is $1$-Lipschitz, the $\cW$-limit of $q_n(x_n)$
		is again $p([x_n]_\cW)$. Continuous \los's theorem, applied also to
		$\sup_x|p_n(x)-q_n(x)|$, gives
		\begin{equation}\label{eq:distance-regularization}
			\lim_{n\to\cW}\sup_{x\in Z_n}|p_n(x)-q_n(x)|=0.
		\end{equation}
		It therefore suffices to approximate $q_n$ uniformly by
		$d_n(\cdot,D_n)$.
		
		For $0\le t\le1$, put
		$r_\eta(t)=\min\{t,(\eta-t)_+\}$, where $s_+=\max\{s,0\}$.
		Approximate nearest points in $D$, the triangle inequality, and
		$\eta$-separation give
		\[
		\sup_x\inf_y\max\{p(y),(d(x,y)-p(x))_+\}=0,
		\qquad
		r_\eta(d(x,y))\le p(x)+p(y).
		\]
		For the second assertion, choose points of $D$ arbitrarily close to
		realizing the two distances. If they coincide, use the bound on
		$d(x,y)$; if they differ, use the bound on $\eta-d(x,y)$.
		
		Consequently, continuous \los's theorem gives
		$a_n,b_n\to_{\cW}0$, where
		\[
		\begin{aligned}
			a_n&=\max_{x\in Z_n}\min_{y\in Z_n}
			\max\{q_n(y),(d_n(x,y)-q_n(x))_+\},\\
			b_n&=\max_{x,y\in Z_n}
			\bigl(r_\eta(d_n(x,y))-q_n(x)-q_n(y)\bigr)_+.
		\end{aligned}
		\]
		Set $\varepsilon_n=a_n+1/(n+1)$ and
		$H_n=\{y\in Z_n:q_n(y)\le\varepsilon_n\}$. The finite minima defining
		$a_n$ show that $H_n$ is nonempty and $d_n(x,H_n)\le q_n(x)+a_n.$
		For $y,z\in H_n$ with $d_n(y,z)\le\eta/2$, the definition of $b_n$
		gives $d_n(y,z)\le2\varepsilon_n+b_n.$
		Choose a maximal subset $D_n\subseteq H_n$ whose distinct points are
		at distance greater than $\eta/2$. Every point of $H_n$ is then within
		$2\varepsilon_n+b_n$ of $D_n$. Since $q_n$ is $1$-Lipschitz, we obtain
		\[
		q_n(x)-\varepsilon_n\le d_n(x,D_n)\le q_n(x)+a_n+2\varepsilon_n+b_n.
		\]
		Together with \eqref{eq:distance-regularization}, these inequalities
		prove \eqref{eq:finite-distance-approximation}.
		
		Every sequence $(x_n)_n \in \prod_nD_n$ has $p([x_n])_\cW =0$
		and therefore represents a point of $D$. Conversely, if $[x_n]_n\in D$, \eqref{eq:finite-distance-approximation} shows that if for each $n$, $y_n$ and $z_n$ are nearest points to $x_n$ in $D_n$, then $[y_n]_\cW = [z_n]_\cW$. Finally, two sequences $(y_n)_n,(z_n)_n \in \algprod D_n$ represent the same element of $\metprod Z_n$ if and only if they agree on a member of $\cW$, by their uniform separation. This proves the claimed bijection.
	\end{proof}
	
	Similarly, using a straightforward application of continuous \los's theorem, one can check the following additional observation.
	
	\begin{lemma}\label{lem:discrete-operations}
		In the setting of Lemma~\ref{lem:discrete}, suppose that a term $t$ of arity $k$, possibly with parameters, induces an operation on $D$. 
		Let $t_n:D_n^k\to Z_n$ be given by evaluating the coordinate terms in the appropriate factor structures. 
		Give $D_n$ a corresponding finite operation by approximating $t_n(\bar x)$ through a nearest point in $D_n$.
		Then these approximating errors  (i.e.~the distance between the evaluation of the coordinate term in the appropriate factor structure and a nearest point to it in $D$) tend to zero along $\cW$, and the canonical bijection $\algprod D_n\to D$ is an isomorphism for this operation.
	\end{lemma}

\begin{bibdiv}
		\begin{biblist}
			\bib{AT}{misc}{
				author = {V.~Alekseev and A.~Thom },
				title = {On non-isomorphic universal sofic groups},
				date = {2024},
				note = {arXiv: 2406.06741}
			}
			\bib{BC}{article}{
				author = {O.~Becker and M.~Chapman},
				title = {Stability of approximate group actions: uniform and probabilistic},
				journal = {J. Eur. Math. Soc.},
				volume = {25},
				number = {9},
				pages = {3599--3632},
				date = {2023}
			}
			\bib{BT}{article}{
				author = {A.~Borel and J.~Tits},
				title = {Homomorphismes abstraits de groupes alg\'ebriques simples},
				journal = {Ann. of Math. (2)},
				volume = {97},
				pages = {499--571},
				date = {1973}
			}
			\bib{CL}{book}{
				author = {V.~Capraro and M.~Lupini },
				title = {Introduction to sofic and hyperlinear groups and Connes' embedding conjecture},
				series = {Lecture Notes in Mathematics},
				volume = {2136},
				publisher = {Springer},
				date = {2015}
			}
			\bib{DBT}{misc}{
				author = {B.~De~Bondt and A.~Thom},
				title = {On automorphism groups of metric reduced products of symmetric groups},
				date = {2024},
				note = {arXiv: 2412.10802}
			}
			\bib{dCOT}{misc}{
				author = {M. De Chiffre},
				author={N. Ozawa},
				author={A. Thom},
				title = {Operator algebraic approach to inverse and stability theorems for amenable groups},
				date = {2017},
				note = {arXiv:1706.04544}
			}
			\bib{DELLM }{article}{
				author = {I. Dinur}, 
				author={S. Evra}, 
				author={R. Livne}, 
				author={A. Lubotzky},
				author={S. Mozes},
				title = {Good locally testable codes},
				journal = {Ann. of Math. (2)},
				volume = {203},
				pages={511--553},
				date = {2026}
			}
			\bib{Dieudonne}{book}{
				author = {J.~Dieudonné},
				title = {La géométrie des groupes classiques},
				series = {Ergebnisse der Mathematik und ihrer Grenzgebiete, 3rd ed.},
				volume = {5},
				publisher = {Springer-Verlag},
				place={Berlin--New York},
				date = {1971}
			}
			\bib{Duret}{incollection}{
				author = {J.-L.~Duret},
				title = {Les corps faiblement algebriquement clos non separablement clos ont la propriete d'independance},
				booktitle = {Model Theory of Algebra and Arithmetic},
				publisher = {Springer},
				place={Berlin--Heidelberg},
				date = {1980},
				pages={136--162}
			}
			\bib{ES}{article}{
				author = {G.~Elek and E.~Szab\'o},
				title = {Hyperlinearity, essentially free actions and $L^2$-invariants. The sofic property},
				journal = {Mathematische Annalen},
				volume = {332},
				number={2},
				pages = {421--441},
				date = {2005}
			}
			\bib{FarahApprox}{article}{
				author={I.~Farah},
				title={Approximate homomorphisms},
				journal={Combinatorica},
				volume={18},
				date={1998}, 
				number={3}, 
				pages={335--348}
			}
			\bib{FGVVCoronaRigidity}{article}{
				author={I.~Farah},
				author={S.~Ghasemi}, 
				author={A.~Vaccaro},
				author={A.~Vignati},
				title={Corona rigidity},
				journal={Bull. Symbolic Logic},
				volume={31},
				date={2025}, 
				number={2}, 
				pages={195--287}
			}
			\bib{FHS}{article}{
				author = {I.~Farah}, 
				author={B.~Hart},
				author={D.~Sherman},
				title = {Model theory of operator algebras II: Model theory},
				journal = {Isr. J. Math},
				volume = {201},
				pages = {477--505},
				date = {2014}
			}
			\bib{Fremlin}{book}{
				author = {D.~H.~Fremlin},
				title = {Measure Theory. Volume 3: Measure Algebras},
				publisher = {S Torres Fremlin},
				place={Colchester},
				date = {2002}
			}
			\bib{HKE}{article}{
				author = {B.~Hayes and S.~Kunnawalkam~Elayavalli},
				title = {On sofic approximations of non amenable groups},
				journal = {Mathematische Zeitschrift},
				volume = {307},
				number = {38},
				date = {2024}
			}
			\bib{JinShelah }{article}{
				author = {R.~Jin and S.~Shelah},
				title = {Compactness of Loeb spaces},
				journal = {Journal of Symbolic Logic},
				volume = {63},
				number = {4},
				pages={1371--1392},
				date = {1998}
			}
			\bib{Kazhdan}{book}{
				author = {B. Bekka},
				author={P. de la Harpe},
				author={A. Valette},
				title = {Kazhdan's Property (T)},
				publisher = {Cambridge University Press},
				date = {2008}
			}
			\bib{KeislerSun}{article}{
				author = {H.~J.~Keisler and Y.~Sun},
				title = {A metric on probabilities, and products of Loeb spaces},
				journal = {Journal of the London Mathematical Society (2)},
				volume = {69},
				number = {1},
				pages={258--272},
				date = {2004}
			}
			\bib{KT}{misc}{
				author = {G.~Kun and A.~Thom},
				title = {Inapproximability of actions and Kazhdan's property (T)},
				date = {2019},
				note = {arXiv: 1901.03963}
			}
			\bib{Kun}{misc}{
				author = {G.~Kun},
				title = {On sofic approximations of Property (T) groups},
				date = {2016},
				note = {arXiv: 1606.04471}
			}
			\bib{Lubotzky }{misc}{
				author = {A.~Lubotzky},
				title = {Ramanujan complexes and high dimensional expanders},
			}
			\bib{LT }{article}{
				author = {P.~L\"ucke and S.~Thomas},
				title = {Automorphism groups of ultraproducts of finite symmetric groups},
				journal = {Communications in Algebra},
				volume = {39},
				number = {10},
				pages={3625--3630},
				date = {2011}
			}
			\bib{Macpherson}{article}{
				author = {D.~Macpherson},
				title = {Model theory of finite and pseudofinite groups},
				journal = {Archive for Mathematical Logic},
				volume = {56},
				pages={159--184},
				date = {2017}
			}
			\bib{ Paunescu }{article}{
				author = {L.~P\u aunescu},
				title = {All automorphisms of the universal sofic group are class-preserving},
				journal = {Rev. Roumaine Math. Pures Appl.},
				volume = {59},
				number={2},
				pages={255--263},
				date = {2014}
			}
			\bib{Ryten}{misc}{
				author = {M.~J.~Ryten},
				title = {Model theory of finite difference fields and simple groups},
				note = {Ph.D. thesis, University of Leeds},
				date = {2007}
			}
			\bib{Shelah}{article}{
				author = {S.~Shelah},
				title = {Vive la différence III},
				journal = {Israel Journal of Mathematics},
				volume = {166},
				pages={61--96},
				date = {2008}
			}
			
			\bib{ Steinberg }{article}{
				author = {R.~Steinberg},
				title = {Automorphisms of finite linear groups},
				journal = {Canadian Journal of Mathematics},
				volume = {12},
				pages={606--615},
				date = {1960}
			}
			\bib{Thomas}{misc}{
				author = {S.~Thomas},
				title = {Classification theory of simple locally finite groups},
				note = {University of London, Bedford College (United Kingdom) ProQuest Dissertations \& Theses},
				date = {1983}
			}
			\bib{Wilson}{incollection}{
				author = {J.~S.~Wilson},
				title = {First-order group theory},
				booktitle={Infinite groups 1994},
				publisher = {de Gruyter},
				place={Berlin},
				date = {1996},
				pages={301--314}
			}
		\end{biblist}
	\end{bibdiv}
\end{document}